\documentclass[11pt,a4paper]{amsart}
\usepackage{lmodern}
\usepackage[T1]{fontenc}
\usepackage[utf8]{inputenc}
\usepackage[margin=27mm]{geometry}
\usepackage{amssymb}
\usepackage{mathtools}
\usepackage{enumitem}
\usepackage{microtype}
\usepackage{tikz}
\usetikzlibrary{arrows.meta}
\usepackage[hidelinks]{hyperref}
\numberwithin{equation}{section}
\newtheorem{theorem}{Theorem}[section]

\newtheorem{lemma}[theorem]{Lemma}
\newtheorem{corollary}[theorem]{Corollary}
\theoremstyle{definition}
\newtheorem{definition}[theorem]{Definition}
\newtheorem{example}[theorem]{Example}
\theoremstyle{remark}
\newtheorem{remark}[theorem]{Remark}

\newcommand{\R}{\mathbb R}
\newcommand{\N}{\mathbb N}
\newcommand{\Z}{\mathbb Z}
\newcommand{\qe}{\mathfrak e}
\renewcommand{\d}{\mathrm d}
\newcommand{\e}{\mathrm e}
\newcommand{\K}{\mathcal K}
\newcommand{\Ko}{\K_{o}}
\newcommand{\J}{\mathfrak J}
\newcommand{\uh}{\underline h}
\newcommand{\oh}{\overline h}
\DeclareMathOperator{\supp}{supp}
\DeclareMathOperator{\dist}{dist}
\DeclareMathOperator{\diam}{diam}

\makeatletter
\renewcommand\paragraph{\@startsection{paragraph}{4}%
  \parindent{.3\linespacing\@plus.25\linespacing}{-.5em}%
  {\normalfont\itshape}}
\makeatother

\begin{document}

\title[Quantization dimensions via ball counts]{Quantization dimensions on metric measure spaces via ball counts}
\author{Marc Kesseböhmer}
\address{Institute for Dynamical Systems, Faculty 3 -- Mathematics and
Computer Science, University of Bremen, Bibliothekstr.\ 5, 28359 Bremen,
Germany}
\email{mhk@uni-bremen.de}
\thanks{Supported through project L3 of the Collaborative Research Centre
TRR 181 \emph{``Energy Transfers in Atmosphere and Ocean''}, funded by the
German Research Foundation (DFG; project number~274762653).}
\date{18 November 2026}

\begin{abstract}
We determine the lower and upper quantization dimensions of every order
$r>0$ and $-d_\infty<r<0$ for Borel probability measures $\mu$ on
complete metric spaces, which need not be compact; here
$d_\infty$ is the lower $L^\infty$-dimension of $\mu$. For $x>0$ let
$\K(x)$ be
the largest number of $\rho$-separated points $z$, over all radii
$\rho>0$, with $\mu(B(z,\rho))\rho^{r}\ge1/x$, and let $h_-\le h_+$ be
its lower and upper logarithmic orders. Then the two dimensions are
$rh_-/(1-h_-)$ and $rh_+/(1-h_+)$ for $r>0$, with $h_-$ and $h_+$
interchanged for $r<0$. The only geometric hypothesis is that, for
every $\varepsilon>0$,
the number of $\rho$-separated points in a ball $B$ of radius $2\rho$,
multiplied by $\mu(B)^{\varepsilon}$, is bounded uniformly in $B$ and
$\rho$. This is scale-invariant and strictly weaker than the doubling
property of the metric space, by which every ball is covered by a
bounded number of balls of half the radius. Only positive
orders require the usual moment condition.
On compact spaces $h_+$ is the critical exponent of an
$L^q$-spectrum of ball masses. Even on $\R^d$ the formulas involving $h_-$ are new, and for measures
with unbounded support all of them are.
\end{abstract}

\maketitle

\section{Introduction}\label{sec:intro}

The quantization dimensions of a probability measure $\mu$ on a metric
space $(S,d)$ are the power-law rates at which $\mu$ can be approximated by measures supported
on $n$ points. For $r>0$ and $n\in\N$ let $\qe_{n,r}$ be the smallest $L^{r}(\mu)$-norm
of the distance to a set of at most $n$ points of $S$; the lower and upper
quantization dimensions $\underline D_r\le\overline D_r$ of order $r$
are the lower and upper limits of $\log n/(-\log\qe_{n,r})$ as
$n\to\infty$. Negative orders are meaningful for $-d_\infty<r<0$, where
$d_\infty$ is the lower $L^\infty$-dimension of $\mu$ \cite{KNneg}; see
Section~\ref{sec:results} for the definitions. We determine both
dimensions, for all these orders, for Borel probability measures on
complete metric spaces. No regularity of the measure is assumed, and
the metric space need be neither compact nor doubling.
Here and
throughout, a metric space is called \emph{doubling} if there is
$N\in\N$ such that every ball of radius $2\rho$ is covered by $N$ balls
of radius $\rho$.

\paragraph{The ball count} Fix an order $r>0$ or $-d_\infty<r<0$ and
write $B(z,\rho)$ for the
open ball of radius $\rho$ about $z$. For $x>0$ let $\K(x)$ be the
largest number of
$\rho$-separated points $z$, over all radii $\rho>0$, with
$\mu(B(z,\rho))\rho^{r}\ge1/x$; see \eqref{eq:Gamma}. Let
\[
h_-:=\liminf_{x\to\infty}\frac{\log\K(x)}{\log x},\qquad
h_+:=\limsup_{x\to\infty}\frac{\log\K(x)}{\log x}.
\]
Theorem~\ref{thm:main} states that
\[
\underline D_r=\frac{rh_-}{1-h_-},\qquad
\overline D_r=\frac{rh_+}{1-h_+}\qquad(r>0),
\]
and that the same formulas hold with $h_-$ and $h_+$ interchanged for
$-d_\infty<r<0$.

\paragraph{Hypotheses} The only geometric hypothesis is the packing
condition \textup{(P)}: with $P_\rho(A)$ denoting the largest number of
$\rho$-separated points in a set $A\subset S$,
\[
\sup_{w\in S,\ \rho>0}P_\rho\bigl(B(w,2\rho)\bigr)\,
\mu\bigl(B(w,2\rho)\bigr)^{\varepsilon}<\infty
\qquad\text{for every }\varepsilon>0.
\]
This condition is scale-invariant and strictly weaker than the doubling
property of the metric space. For $r>0$ we assume in addition a finite moment of order
$r+\delta$ for some $\delta>0$; for negative orders no moment condition is needed.
The hypotheses are sharp (Example~\ref{ex:obstructions}).
Theorem~\ref{thm:restricted} relaxes
\textup{(P)} further, and on
compact spaces $h_+$ is the critical exponent of an $L^q$-spectrum of
ball masses (Corollary~\ref{cor:compact}).

\paragraph{Heuristics} The formula expresses a balance at a common
threshold. Suppose that the quotient $\log\K(x)/\log x$ tends to a
limit $h\ne1$. Suppose further that, for $n=\K(x)$, the error is
carried by $n$ balls $B$ of one radius $\rho$ with $\mu(B)\rho^{r}$
comparable to $1/x$, so that $x\,\qe_{n,r}^{r}/n$ is bounded and bounded
away from zero. Then
\[
\frac{\log n}{-\log\qe_{n,r}}
=\frac{r\log n}{\log x-\log n+O(1)}\longrightarrow\frac{rh}{1-h}
\qquad(x\to\infty).
\]
In the proofs the limit $h$ is replaced by the lower limit $h_-$ and
the upper limit $h_+$. For $r<0$ the map $h\mapsto rh/(1-h)$ is decreasing on
$(1,\infty)$, which interchanges the roles of $h_-$ and $h_+$.

\paragraph{Known results for regular measures} If $\mu$ is regular
with respect to a reference
measure of a fixed dimension $s$, the rate $n^{-1/s}$ is known and the
problem is the behaviour of $n^{1/s}\qe_{n,r}$. This is the subject of
Zador's theorem for measures on $\R^d$ with an absolutely continuous
part \cite{GrafLuschgy2000}, of its extensions to Riemannian manifolds
\cite{AI,Kloeckner} and to metric measure spaces \cite{Aydin}, and of
the results on Ahlfors--David regular measures
\cite{Kloeckner,ZhuAD}.

\paragraph{Singular measures with structure} For singular measures
the dimensions depend on
$r$ and have to be computed. For measures with a product or Markov
structure this is done by partitioning the support into separated
pieces $F$ for which $\mu(F)\diam(F)^{r}$ is comparable to a threshold;
the number of pieces then governs the error
\cite{GrafLuschgy2000,KZsurvey}. In this way the quantization dimension
was determined for self-similar measures by Graf and Luschgy
\cite{GL02} and, notably by Zhu, for self-affine, Markov-type and Moran
measures \cite{KZsurvey,KZBM,ZhuCarpets}.

\paragraph{General measures on $\R^d$} For arbitrary compactly
supported measures on $\R^d$ the pieces are dyadic cubes: \cite{KNZ}
identifies $\overline D_r$, $r>0$, with the Rényi dimension at the
point $q_r$ where the $L^q$-spectrum meets the line through the origin
with slope $r$, \cite{KNneg} determines $\underline D_r$ for negative
orders, and \cite{KNadaptive,KNforests} develop the underlying
partition entropies of set functions on dyadic cubes; see \cite{KNgeom}
for $r=0$. For the two remaining dimensions, $\underline D_r$ with
$r>0$ and $\overline D_r$ with $r<0$, only bounds were available
\cite{KNadaptive,KNneg,KNZ}.

\paragraph{What is new} The count $\K$ is the intrinsic form of these
cylinder and cube counts. Balls of a common radius take the place of
the pieces, and the radius is optimized at a fixed threshold before the
limits in $x$ are taken; for compactly supported measures on $\R^d$
the logarithmic orders of $\K$ are the lower and upper partition
entropies of \cite{KNadaptive,KNforests} (Remark~\ref{rem:dyadic}). To our knowledge,
ball counts have not been used in this way before. Masses of balls have
entered quantization only through one-sided estimates: bounds by
Hausdorff, packing and box dimensions
\cite{GrafLuschgy2000,Potzelberger}, quantization numbers and covering
rates \cite{KZ}, covering numbers of sets of almost full measure in
compact metric spaces \cite{WeedBach}, and Hausdorff densities at a
fixed exponent \cite{Aydin}. None of these determines the quantization
dimensions of a general measure.

Theorem~\ref{thm:main} provides the first formula for
quantization dimensions on metric spaces that requires neither a
prescribed dimension nor a self-similar structure of the measure. On $\R^d$ it is new for measures with unbounded
support, it is independent of any grid, and it determines the two
dimensions for which only bounds were available. Negative orders, so
far studied only for compactly supported measures on $\R^d$
\cite{KNneg}, are covered without any moment condition. On compact
metric spaces, Corollary~\ref{cor:compact} extends the $L^q$-spectrum
formulas of \cite{KNneg,KNZ}, in particular to all compact doubling
metric spaces, on which multifractal analysis is developed in
\cite{KRS}.

\paragraph{Method and organization} The proofs transfer the codebook
arguments of \cite{KNZ}, the envelope for negative orders of
\cite{KNneg} and the stopping counts of \cite{KNadaptive,KNforests}
from dyadic cubes to nested partitions of annuli about a basepoint
(Lemma~\ref{lem:cells}). In contrast with the dyadic cubes of doubling
metric spaces \cite{HK}, a cell may have unboundedly many children.
The packing condition, iterated over the scales, bounds the number of
cells of non-negligible mass and the total mass of the remaining ones
(Lemma~\ref{lem:packing}).

Section~\ref{sec:results} states
the results, Sections~\ref{sec:proof} and~\ref{sec:cor} contain the
proofs, and Section~\ref{sec:examples} the examples.

\section{Ball counts and dimension formulas}\label{sec:results}

\paragraph{Setting and notation}
Let $(S,d)$ be a complete metric space with $\#S\ge2$ and let $\mu$ be a
Borel probability measure on $S$ with $\supp\mu=S$. Balls
$B(z,\rho)=\{y\in S:d(y,z)<\rho\}$ are open, and
$\overline B(z,\rho):=\{y\in S:d(y,z)\le\rho\}$. For $z\in S$ and
$A,F\subset S$ we write $d(z,F):=\inf_{y\in F}d(z,y)$ and
$\dist(A,F):=\inf_{z\in A}d(z,F)$, with $\inf\varnothing:=\infty$;
$\overline A$ is the closure of $A$. We use $\N=\{1,2,\ldots\}$ and
$\N_0=\N\cup\{0\}$. Unless they are introduced explicitly, $C$ and $C'$,
possibly with parameters as subscripts, denote finite positive
constants that may change from one occurrence to the next; they do not
depend on $x$, $\rho$, $n$ or on the points, sets and vertices under
consideration.

For $r\ne0$ and $n\in\N$
the quantization error and the \emph{quantization dimensions of order $r$} are
\[
\qe_{n,r}:=\inf_{F\subset S,\ 1\le\#F\le n}
\Bigl(\int d(z,F)^{r}\,\d\mu(z)\Bigr)^{1/r},
\]
\[
\underline D_{r}:=\liminf_{n\to\infty}\frac{\log n}{-\log\qe_{n,r}},\quad
\overline D_{r}:=\limsup_{n\to\infty}\frac{\log n}{-\log\qe_{n,r}}.
\]
The sets $F$ are called \emph{codebooks}. For $r<0$ we use
$0^{r}=\infty$ and $\infty^{1/r}=0$. Both dimensions
are zero if $\qe_{n,r}=0$ for some $n$. If the two dimensions agree,
we write $D_r$ for their common value.
The assumption $\supp\mu=S$ is a
normalization. Indeed, let $\nu$ be a
Borel probability measure on a complete metric space $(Y,d)$ that is
not a point mass and satisfies $\nu(\supp\nu)=1$, which is automatic if
$Y$ is separable. Then $S:=\supp\nu$ with $\mu:=\nu|_S$ meets the
standing assumptions, and by the last assertion of
Theorem~\ref{thm:main} the dimensions do not change if the sets $F$ are
taken in $Y$.
Following \cite{KNneg}, the \emph{lower $L^\infty$-dimension} of
$\mu$ is
\[
d_\infty:=\liminf_{\rho\downarrow0}
\frac{\log\sup_{z\in S}\mu(B(z,\rho))}{\log\rho}\in[0,\infty],
\]
and $r$ is called \emph{admissible} if $r>0$ or $-d_\infty<r<0$.

The dimensions will be expressed through the following count. For
$A\subset S$ and $\rho>0$, let $P_\rho(A)\in\N_0\cup\{\infty\}$ be the
supremum of the cardinalities of finite $\rho$-separated subsets of $A$,
that is, of finite sets $F\subset A$ with $d(z,z')\ge\rho$ for distinct
$z,z'\in F$. For a given order $r\ne0$, for $x>0$ and $\rho>0$ put
\begin{equation}
\Gamma_\rho(x):=\{z\in S:\mu(B(z,\rho))\rho^{r}\ge x^{-1}\},\qquad
\K(x):=\sup_{\rho>0}P_\rho\bigl(\Gamma_\rho(x)\bigr).
\label{eq:Gamma}
\end{equation}
The dependence on $r$ is not indicated in the notation.

For a
function $f\colon(0,\infty)\to[0,\infty]$ with $f(x)\ge1$ for large $x$
the \emph{lower and upper logarithmic orders} are
\[
h_-(f):=\liminf_{x\to\infty}\frac{\log f(x)}{\log x},\qquad
h_+(f):=\limsup_{x\to\infty}\frac{\log f(x)}{\log x}.
\]
For two such functions we write $f\lessapprox g$ if for every
$\varepsilon>0$ we have $f(x)\le x^{\varepsilon}g(x)$ for all
sufficiently large $x$; for finite $f$ and $g$ this means
\[
\limsup_{x\to\infty}\frac{\log f(x)-\log g(x)}{\log x}\le0 .
\]
Then $h_\pm(f)\le h_\pm(g)$. We call $f$ \emph{subpolynomial} if
$f\lessapprox1$, and we write $f\asymp g$, or call $f$ and $g$
comparable, if $f/g$ and $g/f$ are bounded on the range considered.

\begin{definition}[Packing condition]\label{def:P}
We say that $(S,d,\mu)$ satisfies \emph{condition~\textup{(P)}} if
\begin{equation}
\sup_{w\in S,\ \rho>0}P_\rho\bigl(B(w,2\rho)\bigr)\,
\mu\bigl(B(w,2\rho)\bigr)^{\varepsilon}<\infty
\qquad\text{for every }\varepsilon>0.
\label{eq:P}
\end{equation}
\end{definition}

\paragraph{Scope of the condition}
Thus the number of $\rho$-separated points in a ball of radius $2\rho$
may be unbounded, but it grows more slowly than every power of the
inverse mass of the ball. The condition is invariant under rescaling of
the metric. Every doubling metric space, as defined in the
introduction, satisfies \eqref{eq:P}, whatever the measure: if every
ball of radius $2\rho$ is covered by $N$ balls of radius $\rho$, then
$P_\rho(B(w,2\rho))\le N^{2}$, since the ball is covered by
$N^{2}$ balls of radius $\rho/2$, each of which contains at most one
point of a $\rho$-separated set.
Example~\ref{ex:nondoubling} shows that \eqref{eq:P} is strictly
weaker. With $c\rho$ in place of $2\rho$ the condition becomes stronger
as $c$ increases. The radius $2\rho$ suffices, because the bound can be
iterated over the scales $\rho,2\rho,4\rho,\ldots$ if the mass is
measured at the separated points themselves (Lemma~\ref{lem:packing}).

\paragraph{Properness}
Condition~\eqref{eq:P} implies that $S$ is \emph{proper}, that is,
that closed bounded subsets of $S$ are compact. Indeed, let $w\in S$
and $R>0$. Since $\mu(B(w,R))>0$, the number $P_{R/2}(B(w,R))$ is
finite by \eqref{eq:P}. Hence a maximal $R/2$-separated subset of
$B(w,R)$ is finite, and $B(w,R)$ is covered by the finitely many balls
of radius $R/2$ about its points. Applying this to each of these balls
and iterating, we see that $B(w,R)$ is covered by finitely many balls
of radius $2^{-n}R$ for every $n\in\N$. Thus bounded sets are totally
bounded, and completeness gives compact closures. In particular $S$ is
separable.

\begin{theorem}[Quantization dimensions from ball counts]\label{thm:main}
Assume \textup{(P)} and let $r$ be admissible. If $r>0$, suppose in
addition that for some $o\in S$ and $\delta>0$
\begin{equation}
M:=\int\bigl(1+d(o,z)\bigr)^{r+\delta}\,\d\mu(z)<\infty.
\label{eq:moment}
\end{equation}
Then $\K(x)$ is finite for every $x>0$ and positive for large $x$. With
$h_\pm:=h_\pm(\K)$ and the convention $r\cdot1/(1-1)=+\infty$,
\begin{equation}
\bigl(\underline D_{r},\overline D_{r}\bigr)=
\begin{cases}
\Bigl(\dfrac{rh_{-}}{1-h_{-}},\dfrac{rh_{+}}{1-h_{+}}\Bigr), & r>0,\\[10pt]
\Bigl(\dfrac{rh_{+}}{1-h_{+}},\dfrac{rh_{-}}{1-h_{-}}\Bigr), & r<0.
\end{cases}
\label{eq:dimensions}
\end{equation}
If $r>0$, then $0\le h_{-}\le h_{+}\le1$. If $r<0$, then
\begin{equation}
1\le h_{-}\le h_{+}\le\frac{d_\infty}{d_\infty+r},
\qquad \underline D_{r}\ge d_\infty,
\label{eq:negativebounds}
\end{equation}
where the upper bound is read as $1$ if $d_\infty=\infty$. Both
dimensions remain unchanged if $S$ is a closed subset of a metric space
$(Y,d)$ and $F$ ranges over subsets of $Y$ in the definition of
$\qe_{n,r}$.
\end{theorem}

\paragraph{Existence and sharpness}
Since $t\mapsto rt/(1-t)$ is strictly increasing on $[0,1]$ for $r>0$
and strictly decreasing on $[1,\infty)$ for $r<0$, the dimension
$D_r$ exists if and only if $h_-=h_+$. For
negative orders \textup{(P)} is the only hypothesis; no moment
condition is imposed. Neither hypothesis for positive orders can be
weakened in the obvious way. Example~\ref{ex:obstructions}(a) contains,
for every $s>0$, a compact space with $d_\infty=1$ on which the
supremum in \eqref{eq:P} is finite for all
$\varepsilon\ge s$, but \eqref{eq:dimensions} fails; thus the exponent
$\varepsilon$ cannot be fixed. In Example~\ref{ex:obstructions}(c), on
a closed subset of $\R$, the moment of order $r$ is finite but
\eqref{eq:dimensions} fails.

\paragraph{A general lower bound}
For positive orders the bound $\underline D_r\ge d_\infty$ of
\eqref{eq:negativebounds} holds as well, and it requires neither
\textup{(P)} nor \eqref{eq:moment}. Indeed, let $r>0$ and
$0<s<d_\infty$. Then $\mu(B(z,\rho))\le\rho^{s}$ for all $z\in S$ and
all sufficiently small $\rho>0$, so that
$\mu\{z:d(z,F)<\rho\}\le n\rho^{s}$ for every $F\subset S$ with
$\#F\le n$. With $\rho:=(2n)^{-1/s}$ this gives
$\qe_{n,r}^{r}\ge\rho^{r}(1-n\rho^{s})=(2n)^{-r/s}/2$ for large $n$,
and hence $\underline D_r\ge s$ whenever $\qe_{n,r}\to0$. Thus
$\underline D_r\ge d_\infty$ in this case, and in particular
$\underline D_r=\overline D_r=\infty$ if $d_\infty=\infty$. Whenever
\eqref{eq:dimensions} holds, the bound is equivalent to
$h_-\ge d_\infty/(d_\infty+r)$ for $r>0$, with the same convention as
in \eqref{eq:negativebounds}; this is the counterpart of
\eqref{eq:negativebounds} for positive orders.

\paragraph{Ahlfors regular measures}
As a first illustration, let $S$ be compact and let $\mu$ be Ahlfors
regular of dimension $s>0$, that is, for some $C\ge1$,
\[
C^{-1}\rho^{s}\le\mu(B(z,\rho))\le C\rho^{s}\qquad
(z\in S,\ 0<\rho\le\diam S).
\]
Then $S$ is doubling, $d_\infty=s$, and $P_\rho(S)$ is comparable to
$\rho^{-s}$ for these $\rho$. Let $r$ be admissible, so that $s+r>0$.
Since $\mu(B(z,\rho))\rho^{r}$ is comparable to $\rho^{s+r}$, we have,
for $x>0$ and these $\rho$,
$\Gamma_\rho(x)=S$ if $\rho^{s+r}\ge C/x$ and
$\Gamma_\rho(x)=\varnothing$ if $\rho^{s+r}<1/(Cx)$, while a radius
$\rho>\diam S$ admits at most one point. Hence there is $C'\ge1$ such
that, for large $x$,
\[
\frac{x^{s/(s+r)}}{C'}\le\K(x)\le C'x^{s/(s+r)},\qquad
h_-=h_+=\frac{s}{s+r},\qquad
D_r=\frac{rh_\pm}{1-h_\pm}=s .
\]
This is the rate $n^{-1/s}$ known for Ahlfors regular measures in the
Euclidean and Riemannian settings \cite{Kloeckner,ZhuAD}; here it holds
on compact metric spaces and for negative orders as well.

\paragraph{The relaxed packing condition}
Condition \textup{(P)} can be relaxed. We say that $(S,d,\mu)$
satisfies \emph{condition~\textup{(P$'$)}} if for every
$\varepsilon>0$ there is $C_{\varepsilon}<\infty$ with
\begin{equation}
P_\rho\bigl(B(w,2\rho)\bigr)\le C_{\varepsilon}
\bigl(\rho+\rho^{-1}+\mu(B(w,2\rho))^{-1}\bigr)^{\varepsilon}
\qquad(w\in S,\ \rho>0).
\label{eq:Pprime}
\end{equation}
Compared with \textup{(P)}, the packing numbers may in addition grow
subpolynomially in $\rho$ at large scales and in $1/\rho$ at small
scales. The term $\rho^{-1}$ is redundant if $d_\infty>0$: if
$0<s<d_\infty$, then $\mu(B(w,2\rho))\le C_{s}\rho^{s}$ for all
$w\in S$ and $\rho>0$, so that
$\rho^{-1}\le C'_{s}\mu(B(w,2\rho))^{-1/s}$. It matters only
near points at which the mass of small balls does not decay like a
power of the radius, for instance near atoms. Condition \textup{(P)}
implies \textup{(P$'$)}, and \textup{(P$'$)} implies that $S$ is
proper, by the argument given for \textup{(P)}.

\paragraph{The restricted count} The term $\rho$ in
\eqref{eq:Pprime} makes
it necessary to restrict the radii in the count for positive orders.
Fix a point $o\in S$ and put, for $x>0$,
\begin{equation}
\Ko(x):=\sup_{\rho>0}P_\rho\bigl(\Gamma_\rho(x)\setminus B(o,2\rho)\bigr).
\label{eq:counts}
\end{equation}
Thus $\Ko$ only takes into account centres $z$ with
$\rho\le d(o,z)/2$. For positive orders, this restriction concerns
balls that reach towards $o$. For $\rho>0$ and $x>0$ set
\[
D_{\rho}:=\bigl\{z\in S\setminus\{o\}:
B(z,\rho)\cap B(o,d(o,z)/2)\ne\varnothing\bigr\},\qquad
I(x):=1+\sup_{\rho\ge1}P_\rho\bigl(\Gamma_\rho(x)\cap D_{\rho}\bigr).
\]

\begin{theorem}[Restricted radii]\label{thm:restricted}
Assume \textup{(P$'$)}, let $r$ be admissible, and suppose
\eqref{eq:moment} if $r>0$.
\begin{enumerate}[label=\textup{(\roman*)}]
\item The count $\Ko(x)$ is finite for every $x>0$ and positive for
large $x$, and \eqref{eq:dimensions}, the bounds on $h_\pm$ stated in
Theorem~\textup{\ref{thm:main}} and its last assertion hold with
$h_\pm(\Ko)$ in place of $h_\pm$. These orders do not depend on $o$.
\item If $r<0$, then $\K(x)<\infty$ for every $x>0$ and
$h_\pm(\K)=h_\pm(\Ko)$. Thus all assertions of
Theorem~\textup{\ref{thm:main}} hold under \textup{(P$'$)}.
\item If $r>0$, then there is a subpolynomial function $\Lambda$ such
that, for all sufficiently large $x$,
\begin{equation}
\Ko(x)\le\K(x)\le\Ko(x)+I(x)+\Lambda(x).
\label{eq:allcompare}
\end{equation}
Consequently $\K(x)<\infty$ for every $x>0$,
$h_\pm(\K)=h_\pm(\Ko)$ and all assertions of
Theorem~\textup{\ref{thm:main}} hold if
\begin{equation}
I\lessapprox\Ko .
\label{eq:inward}
\end{equation}
\end{enumerate}
\end{theorem}

\paragraph{Sufficient conditions for \eqref{eq:inward}}
Condition \eqref{eq:inward} holds if \eqref{eq:Pprime} holds without
the term $\rho$, that is, if for every $\varepsilon>0$ there is
$C_{\varepsilon}<\infty$ with
\begin{equation}
P_\rho\bigl(B(w,2\rho)\bigr)\le C_{\varepsilon}
\bigl(\rho^{-1}+\mu(B(w,2\rho))^{-1}\bigr)^{\varepsilon}
\qquad(w\in S,\ \rho>0);
\label{eq:Psmall}
\end{equation}
see Section~\ref{sec:cor}. This is the case under \textup{(P)}, and
under \textup{(P$'$)} if $S$ is bounded. Condition \eqref{eq:inward}
also holds under \textup{(P$'$)} if $d$ is an ultrametric. It does not
follow from \textup{(P$'$)} and \eqref{eq:moment}: in
Example~\ref{ex:obstructions}(b) all moments are finite and $D_r=0$ for
$r>0$, but $\K\equiv\infty$.

\begin{remark}[The constants in the restricted count]\label{rem:constants}
The factor $2$ in \eqref{eq:counts} and the factor $1/2$ in the
definition of $D_\rho$ are chosen for convenience. For
$a,\theta\in(0,1)$ and $x>0$ let
\[
\K^{a}(x):=\sup_{\rho>0}P_\rho\bigl(\Gamma_\rho(x)\setminus
B(o,\rho/a)\bigr),\qquad
I_\theta(x):=1+\sup_{\rho\ge1}P_\rho\bigl(\Gamma_\rho(x)\cap
D_{\rho,\theta}\bigr),
\]
where $D_{\rho,\theta}:=\{z\in S\setminus\{o\}:B(z,\rho)\cap
B(o,\theta\,d(o,z))\ne\varnothing\}$; thus $\Ko=\K^{1/2}$ and
$I=I_{1/2}$. Under the assumptions of Theorem~\ref{thm:restricted}
there is, for any $a<a'$ and $\theta<\theta'$ in $(0,1)$, a
subpolynomial function $\Lambda$ such that, for large $x$,
\begin{equation}
\K^{a}\le\K^{a'}\le\K^{a}+\Lambda,\qquad
I_\theta\le I_{\theta'}\le I_\theta+\Lambda\quad(r>0);
\label{eq:constants}
\end{equation}
see Section~\ref{sec:cor}. Consequently $h_\pm(\K^{a})=h_\pm(\Ko)$ for
every $a\in(0,1)$, and \eqref{eq:inward} holds if and only if
$I_\theta\lessapprox\K^{a}$ for some, equivalently for all,
$a,\theta\in(0,1)$. No generality is lost by fixing $a=\theta=1/2$. The
restriction to $a<1$ is essential
(Example~\ref{ex:obstructions}(b)).
\end{remark}

\paragraph{Compact spaces and the $L^q$-spectrum}
For compact $S$, $q>0$ and $\rho>0$ define
\begin{equation}
Z(q,\rho):=\sup\Bigl\{\sum_{z\in F}\mu(B(z,\rho))^{q}:
F\subset S\text{ finite, }\rho\text{-separated}\Bigr\},\qquad
\beta(q):=\limsup_{\rho\downarrow0}\frac{\log Z(q,\rho)}{\log(1/\rho)},
\label{eq:spectrum}
\end{equation}
and the critical exponent
\[
q_r:=\inf\{q>0:\beta(q)<rq\}\in[0,\infty].
\]
The function $\beta$ is a packing form of the $L^q$-spectrum of $\mu$;
compare \cite[Section~2]{KRS} for doubling metric spaces. For
$S\subset\R^d$ it coincides with the spectrum defined by moment sums
over mesh cubes \cite[Chapter~17]{Falconer}.

\begin{corollary}[Compact spaces]\label{cor:compact}
If $S$ is compact and satisfies \textup{(P$'$)}, then all assertions of
Theorem~\textup{\ref{thm:main}} hold and $q_r=h_+(\K)<\infty$ for every
admissible $r$. Hence
\[
\overline D_{r}=\frac{rq_{r}}{1-q_{r}}\quad(r>0),\qquad
\underline D_{r}=\frac{rq_{r}}{1-q_{r}}\quad(r<0).
\]
\end{corollary}

\begin{remark}[Dyadic partition entropies]\label{rem:dyadic}
On the unit cube of $\R^m$ the logarithmic orders of $\K$ are the
dyadic partition entropies of \cite{KNadaptive,KNforests}, so that
Theorem~\ref{thm:main} contains and completes the formulas known in
this setting. Precisely,
let $m\in\N$, let $\nu$ be a Borel probability measure on $[0,1]^m$
that is not a point mass, and let $S:=\supp\nu$ carry the Euclidean
metric and the measure $\mu:=\nu|_S$. As a closed subset of the cube,
$S$ is compact, and it is a doubling metric space, like every subset
of $\R^m$ and whatever the measure $\nu$: a ball of radius $2\rho$ in $\R^m$ is covered by $C_m$ balls of radius
$\rho/2$, each of which lies in the ball of radius $\rho$ about any of
its points. Hence \eqref{eq:P} and \eqref{eq:moment} hold. A
\emph{dyadic cube} of generation $n\in\N_0$ is a set
$Q=\prod_{i=1}^{m}(k_i2^{-n},(k_i+1)2^{-n}]$ with $k\in\Z^m$; its side
length is $\ell(Q):=2^{-n}$. The number $d_\infty$ equals the
$\infty$-dimension $\dim_\infty(\nu)$ of \cite{KNneg}, because every
ball of radius $\rho$ meets
at most $3^m$ dyadic cubes of side length in $[\rho,2\rho)$, and every
dyadic cube of side length $\ell$ is contained in the ball of radius
$2\sqrt m\,\ell$ about each of its points. By the last assertion of
Theorem~\ref{thm:main}, the sets $F$ in the definition of $\qe_{n,r}$ may
be taken in $\R^m$.

For admissible $r$ let
\[
\J_{\nu,r}(Q):=\max_{R\subset Q}\nu(R)\ell(R)^{r}
\]
be the measure envelope on dyadic cubes \cite[Section~1.3]{KNneg},
where $R$ ranges over the dyadic subcubes of $Q$; for $r>0$ it equals $\nu(Q)\ell(Q)^{r}$. For $x>0$ let
\[
N^*_{\nu,r}(x):=\sup_{n\ge0}\,\#\bigl\{Q\text{ dyadic}:\ \ell(Q)=2^{-n},\
\J_{\nu,r}(Q)\ge x^{-1}\bigr\}
\]
be the largest number of dyadic cubes of one generation on which the
envelope is at least $x^{-1}$. There is $C\ge1$ such that, for large
$x$,
\begin{equation}
N^*_{\nu,r}(x)\le C(1+\log x)\,\K(Cx),\qquad \K(x)\le C\,N^*_{\nu,r}(Cx).
\label{eq:dyadic-compare}
\end{equation}
For the first inequality, choose in each of $N^*_{\nu,r}(x)$ such cubes a
dyadic subcube $R$ with $\nu(R)\ell(R)^{r}\ge x^{-1}$. These subcubes
are disjoint. For $r>0$ they have the same side length. For $r<0$
their side lengths are at least a fixed negative power of $x$, as in
\eqref{eq:negwindow}, so at least $N^*_{\nu,r}(x)/(C(1+\log x))$ of them have a
common side length. Let $\ell$ be this side length. Each of these
subcubes contains a point $z_R\in S$, and $R\subset B(z_R,\rho)$ for
$\rho:=2\sqrt m\,\ell$, whence $z_R\in\Gamma_\rho(Cx)$. A ball of radius
$\rho$ meets at most $C$ of the subcubes, so a fixed proportion of the
points $z_R$ can be chosen $\rho$-separated. For the second inequality,
let $F\subset\Gamma_\rho(x)$ be finite and $\rho$-separated. If
$\rho\ge1$, then $\#F\le P_1(S)$. Otherwise choose $n\in\N$ with
$2^{-n}\le\rho<2^{1-n}$. For $z\in F$ the ball $B(z,\rho)$ meets at
most $5^m$ cubes of generation $n$, and one of them, $Q_z$, satisfies
$\nu(Q_z)\ge5^{-m}\mu(B(z,\rho))$; hence
$\J_{\nu,r}(Q_z)\ge\nu(Q_z)2^{-nr}\ge(Cx)^{-1}$. Each cube equals $Q_z$
for at most $C$ points $z\in F$.

Since $\J_{\nu,r}(Q)\le C\ell(Q)^{\vartheta}$ for some $\vartheta>0$,
the lower and upper logarithmic orders of $N^*_{\nu,r}$ are the lower and upper
partition entropies $\uh_{\nu,r}$ and $\oh_{\nu,r}$ of $\J_{\nu,r}$
\cite[Theorem~2.7]{KNforests}. By \eqref{eq:dyadic-compare},
\[
h_-(\K)=\uh_{\nu,r},\qquad h_+(\K)=\oh_{\nu,r}
\]
for every admissible $r$. Thus $\K$ is an intrinsic substitute for the
dyadic stopping count, and Theorem~\ref{thm:main} expresses both
quantization dimensions of $\nu$ through the partition entropies of
$\J_{\nu,r}$: the upper entropy determines $\overline D_r$ for $r>0$
and $\underline D_r$ for $r<0$, and the lower entropy determines the
other two dimensions. For earlier results in this setting see \cite{KNZ} for
$\overline D_r$ with $r>0$ and \cite{KNneg} for $\underline D_r$ with
$r<0$. For $r=0$ see \cite{KNgeom}.
\end{remark}

\section{Stopping counts on nested partitions}\label{sec:proof}

Throughout this section we assume \textup{(P$'$)}, let
$r$ be admissible, and assume \eqref{eq:moment} if $r>0$; $o\in S$ is
the point fixed before \eqref{eq:counts}.

\subsection{Iterated packing and nested partitions of annuli}

The following lemma extends \textup{(P$'$)} from balls of radius
$2\rho$ to balls of radius $c\rho$, provided that the mass is bounded
from below at each of the separated points, and it bounds the total
mass of sets of small mass attached to such points.

\begin{lemma}[Iterated packing]\label{lem:packing}
Let $c\ge1$. For every $\varepsilon\in(0,1/2]$ there is
$C_{c,\varepsilon}<\infty$ with the following properties. Let $\rho>0$,
$m>0$ and $w\in S$, and let $F\subset B(w,c\rho)$ be $\rho$-separated.
\begin{enumerate}[label=\textup{(\alph*)}]
\item If $\mu(B(z,2\rho))\ge m$ for all $z\in F$, then
\begin{equation}
\#F\le C_{c,\varepsilon}\bigl(\rho+\rho^{-1}+m^{-1}\bigr)^{\varepsilon}.
\label{eq:packing}
\end{equation}
\item If $G_z\subset B(z,2\rho)$, $z\in F$, are Borel sets with
$\mu(G_z)\le m$, then
\begin{equation}
\sum_{z\in F}\mu(G_z)\le C_{c,\varepsilon}
\bigl(\rho+\rho^{-1}+m^{-1}\bigr)^{\varepsilon}\,m.
\label{eq:masssum}
\end{equation}
\item Let $A,C>0$. There is a subpolynomial function $\Lambda$ such
that, whenever $x\ge2$ and
\begin{equation}
C^{-1}x^{-A}\le\rho\le Cx^{A},\qquad m\ge C^{-1}x^{-A},
\label{eq:window}
\end{equation}
we have $\#F\le\Lambda(x)$ in \textup{(a)} and
$\sum_{z\in F}\mu(G_z)\le\Lambda(x)\,m$ in \textup{(b)}. Moreover,
under \eqref{eq:window}, every finite $\rho$-separated set
$F'\subset S$ with $\mu(B(z,2\rho))\ge m$ for all $z\in F'$ contains,
for every $\rho'\in(0,c\rho]$, a $\rho'$-separated subset $E$ with
$\#E\ge\#F'/\Lambda(x)$.
\end{enumerate}
\end{lemma}

\begin{proof}
Let $k\in\N$ be the smallest integer with $2^{k}\ge2c$, so that
$2^{k}<4c$. Let $\varepsilon'>0$, let $C_{\varepsilon'}$ be as in
\eqref{eq:Pprime}, and put
$T:=C_{\varepsilon'}(4c)^{\varepsilon'}
(\rho+\rho^{-1}+m^{-1})^{\varepsilon'}$.

(a) We may assume that $F$ is finite. Let $0\le i<k$ and $z\in F$.
Since $\mu(B(z,2^{i+1}\rho))\ge\mu(B(z,2\rho))\ge m$, condition
\eqref{eq:Pprime} with the centre $z$ and the radius $2^{i}\rho$ gives
\[
P_{2^{i}\rho}\bigl(B(z,2^{i+1}\rho)\bigr)\le C_{\varepsilon'}
\bigl(2^{i}\rho+2^{-i}\rho^{-1}+m^{-1}\bigr)^{\varepsilon'}\le T .
\]
Put $F_0:=F$. If $F_i\subset F$ is $2^{i}\rho$-separated, choose points
of $F_i$ successively and discard, after each choice of a point $z$,
all points of $F_i$ in $B(z,2^{i+1}\rho)$; together with $z$ these are
at most $T$ points. The chosen points form a $2^{i+1}\rho$-separated
set $F_{i+1}\subset F_i$ with $\#F_{i+1}\ge\#F_i/T$. Any two points of
$B(w,c\rho)$ have distance less than $2c\rho\le2^{k}\rho$, so
$\#F_k\le1$ and therefore $\#F\le T^{k}$. With
$\varepsilon':=\varepsilon/k$ this is \eqref{eq:packing}.

(b) For $i\in\N_0$ let $F^{(i)}$ be the set of all $z\in F$ with
$2^{-i-1}m<\mu(G_z)\le2^{-i}m$. Since $\mu(B(z,2\rho))\ge\mu(G_z)$,
part~(a) gives $\#F^{(i)}\le C_{c,\varepsilon}2^{(i+1)\varepsilon}
(\rho+\rho^{-1}+m^{-1})^{\varepsilon}$. Hence
\[
\sum_{z\in F}\mu(G_z)\le\sum_{i\ge0}2^{-i}m\,\#F^{(i)}
\le C_{c,\varepsilon}\bigl(\rho+\rho^{-1}+m^{-1}\bigr)^{\varepsilon}m
\sum_{i\ge0}2^{-i+(i+1)\varepsilon},
\]
and the last series is at most $5$ because $\varepsilon\le1/2$. This
is \eqref{eq:masssum} after enlarging $C_{c,\varepsilon}$.

(c) Under \eqref{eq:window} we have
$\rho+\rho^{-1}+m^{-1}\le3Cx^{A}$. Hence the first assertion holds with
$\Lambda(x):=\inf\{C_{c,\varepsilon}(3Cx^{A})^{\varepsilon}:
0<\varepsilon\le1/2\}$, which is subpolynomial. For the second
assertion, each $z\in F'$ has at most $\Lambda(x)$ points of $F'$ in
$B(z,c\rho)$, by~(a) applied to $F'\cap B(z,c\rho)$. Choosing points of
$F'$ successively and discarding, after each choice, all points at
distance less than $\rho'$ from it gives $E$.
\end{proof}

\begin{figure}[t]
\centering
\begin{tikzpicture}[scale=0.93,
  cellline/.style={line width=.3pt,black!55},
  childline/.style={line width=.3pt,black!60},
  cellthick/.style={line width=.8pt},
  cellfill/.style={black!13},
  annulus/.style={line width=.7pt},
  ball/.style={densely dashed,line width=.4pt},
  hat/.style={-{Stealth[length=3pt,width=2.4pt]},line width=.3pt,black!70},
  zoom/.style={line width=.3pt,black!50,densely dotted},
  edge/.style={line width=.4pt},
  stub/.style={line width=.3pt,black!45,densely dotted},
  active/.style={circle,fill=black,inner sep=1.5pt},
  stopped/.style={circle,draw=black,fill=white,line width=.5pt,inner sep=1.4pt},
  lab/.style={inner sep=1.2pt,fill=white,fill opacity=.82,text opacity=1},
  plain/.style={inner sep=1.2pt}]
\begin{scope}
\begin{scope}[even odd rule]
\clip (0,0) circle (0.620);
\draw[cellline] (-2.383,-6.000) -- (-1.339,-6.000) -- (0.006,-0.391) -- (-0.214,-0.174) -- (-0.301,-0.173) -- cycle;
\draw[cellline] (-1.339,-6.000) -- (6.000,-6.000) -- (6.000,-5.827) -- (0.223,-0.306) -- (0.006,-0.391) -- cycle;
\draw[cellline] (-0.214,-0.174) -- (0.006,-0.391) -- (0.223,-0.306) -- (0.289,-0.025) -- (0.088,0.131) -- cycle;
\draw[cellline] (-6.000,1.729) -- (-6.000,-0.454) -- (-0.336,-0.145) -- (-0.409,0.184) -- cycle;
\draw[cellline] (-0.267,1.118) -- (-0.266,0.287) -- (0.079,0.162) -- (0.135,0.324) -- cycle;
\draw[cellline] (6.000,-5.827) -- (6.000,-3.503) -- (0.359,-0.014) -- (0.289,-0.025) -- (0.223,-0.306) -- cycle;
\draw[cellline] (1.117,0.832) -- (0.135,0.324) -- (0.079,0.162) -- (0.088,0.131) -- (0.289,-0.025) -- (0.359,-0.014) -- cycle;
\draw[cellline] (-1.417,6.000) -- (-6.000,6.000) -- (-6.000,1.729) -- (-0.409,0.184) -- (-0.266,0.287) -- (-0.267,1.118) -- cycle;
\draw[cellline] (-6.000,-6.000) -- (-2.383,-6.000) -- (-0.301,-0.173) -- (-0.336,-0.145) -- (-6.000,-0.454) -- cycle;
\draw[cellline] (6.000,4.592) -- (6.000,6.000) -- (-1.417,6.000) -- (-0.267,1.118) -- (0.135,0.324) -- (1.117,0.832) -- cycle;
\draw[cellline] (-0.409,0.184) -- (-0.336,-0.145) -- (-0.301,-0.173) -- (-0.214,-0.174) -- (0.088,0.131) -- (0.079,0.162) -- (-0.266,0.287) -- cycle;
\draw[cellline] (6.000,-3.503) -- (6.000,4.592) -- (1.117,0.832) -- (0.359,-0.014) -- cycle;
\end{scope}
\begin{scope}[even odd rule]
\clip (0,0) circle (1.320) (0,0) circle (0.620);
\draw[cellline] (0.856,-0.464) -- (0.267,-0.129) -- (0.318,-0.911) -- (0.339,-0.926) -- (0.882,-0.777) -- cycle;
\draw[cellline] (-0.576,0.785) -- (-0.437,0.494) -- (-0.228,0.381) -- (0.133,0.941) -- (-0.163,1.496) -- cycle;
\draw[cellline] (-1.105,-6.000) -- (1.612,-6.000) -- (0.339,-0.926) -- (0.318,-0.911) -- (-0.116,-0.959) -- cycle;
\draw[cellline] (-0.437,0.494) -- (-0.576,0.785) -- (-1.902,1.238) -- (-0.936,0.250) -- cycle;
\draw[cellline] (-0.966,0.002) -- (-5.754,-1.766) -- (-0.834,-0.587) -- (-0.736,-0.224) -- cycle;
\draw[cellline] (0.557,0.249) -- (0.837,0.283) -- (2.102,1.959) -- (0.424,0.862) -- cycle;
\draw[cellline] (6.000,-0.675) -- (6.000,5.663) -- (2.102,1.959) -- (0.837,0.283) -- (1.253,-0.138) -- cycle;
\draw[cellline] (-2.754,-6.000) -- (-1.105,-6.000) -- (-0.116,-0.959) -- (-0.302,-0.789) -- (-0.586,-0.824) -- cycle;
\draw[cellline] (0.837,0.283) -- (0.557,0.249) -- (0.211,-0.040) -- (0.267,-0.129) -- (0.856,-0.464) -- (1.253,-0.138) -- cycle;
\draw[cellline] (-0.736,-0.224) -- (-0.834,-0.587) -- (-0.586,-0.824) -- (-0.302,-0.789) -- (-0.088,-0.071) -- cycle;
\draw[cellline] (6.000,5.663) -- (6.000,6.000) -- (-0.473,6.000) -- (-0.163,1.496) -- (0.133,0.941) -- (0.424,0.862) -- (2.102,1.959) -- cycle;
\draw[cellline] (-6.000,-6.000) -- (-2.754,-6.000) -- (-0.586,-0.824) -- (-0.834,-0.587) -- (-5.754,-1.766) -- (-6.000,-1.840) -- cycle;
\draw[cellline] (0.318,-0.911) -- (0.267,-0.129) -- (0.211,-0.040) -- (-0.015,-0.006) -- (-0.088,-0.071) -- (-0.302,-0.789) -- (-0.116,-0.959) -- cycle;
\draw[cellline] (-0.936,0.250) -- (-1.902,1.238) -- (-6.000,3.771) -- (-6.000,-1.840) -- (-5.754,-1.766) -- (-0.966,0.002) -- cycle;
\draw[cellline] (-0.473,6.000) -- (-6.000,6.000) -- (-6.000,3.771) -- (-1.902,1.238) -- (-0.576,0.785) -- (-0.163,1.496) -- cycle;
\draw[cellline] (6.000,-5.277) -- (6.000,-0.675) -- (1.253,-0.138) -- (0.856,-0.464) -- (0.882,-0.777) -- cycle;
\draw[cellline] (1.612,-6.000) -- (6.000,-6.000) -- (6.000,-5.277) -- (0.882,-0.777) -- (0.339,-0.926) -- cycle;
\draw[cellline] (-0.228,0.381) -- (-0.437,0.494) -- (-0.936,0.250) -- (-0.966,0.002) -- (-0.736,-0.224) -- (-0.088,-0.071) -- (-0.015,-0.006) -- cycle;
\draw[cellline] (0.133,0.941) -- (-0.228,0.381) -- (-0.015,-0.006) -- (0.211,-0.040) -- (0.557,0.249) -- (0.424,0.862) -- cycle;
\end{scope}
\begin{scope}[even odd rule]
\clip (0,0) circle (2.350) (0,0) circle (1.320);
\draw[cellline] (-6.000,5.962) -- (-6.000,2.679) -- (-1.510,0.342) -- (-1.232,0.403) -- (-1.111,1.537) -- cycle;
\draw[cellline] (0.144,-6.000) -- (2.111,-6.000) -- (0.960,-1.567) -- (-0.093,-0.994) -- cycle;
\draw[cellline] (1.833,6.000) -- (0.827,6.000) -- (-0.352,1.677) -- (0.418,0.476) -- (0.827,0.903) -- cycle;
\draw[cellline] (0.007,-0.008) -- (-0.164,-0.890) -- (-0.093,-0.994) -- (0.960,-1.567) -- (1.587,-0.994) -- (1.396,-0.305) -- (0.353,0.269) -- cycle;
\draw[cellline] (-6.000,-6.000) -- (-3.901,-6.000) -- (-1.161,-1.372) -- (-1.846,-0.502) -- (-6.000,-1.789) -- cycle;
\draw[cellline] (-3.901,-6.000) -- (0.144,-6.000) -- (-0.093,-0.994) -- (-0.164,-0.890) -- (-1.161,-1.372) -- cycle;
\draw[cellline] (-1.510,0.342) -- (-6.000,2.679) -- (-6.000,-1.789) -- (-1.846,-0.502) -- cycle;
\draw[cellline] (2.111,-6.000) -- (6.000,-6.000) -- (6.000,-3.213) -- (1.587,-0.994) -- (0.960,-1.567) -- cycle;
\draw[cellline] (5.026,1.076) -- (0.827,0.903) -- (0.418,0.476) -- (0.353,0.269) -- (1.396,-0.305) -- cycle;
\draw[cellline] (6.000,1.276) -- (6.000,6.000) -- (1.833,6.000) -- (0.827,0.903) -- (5.026,1.076) -- cycle;
\draw[cellline] (0.827,6.000) -- (-6.000,6.000) -- (-6.000,5.962) -- (-1.111,1.537) -- (-0.352,1.677) -- cycle;
\draw[cellline] (6.000,-3.213) -- (6.000,1.276) -- (5.026,1.076) -- (1.396,-0.305) -- (1.587,-0.994) -- cycle;
\draw[cellline] (-0.164,-0.890) -- (0.007,-0.008) -- (-1.232,0.403) -- (-1.510,0.342) -- (-1.846,-0.502) -- (-1.161,-1.372) -- cycle;
\draw[cellline] (-1.111,1.537) -- (-1.232,0.403) -- (0.007,-0.008) -- (0.353,0.269) -- (0.418,0.476) -- (-0.352,1.677) -- cycle;
\end{scope}
\begin{scope}[even odd rule]
\clip (0,0) circle (1.320) (0,0) circle (0.620);
\fill[cellfill] (0.557,0.249) -- (0.837,0.283) -- (2.102,1.959) -- (0.424,0.862) -- cycle;
\draw[cellline] (0.557,0.249) -- (0.837,0.283) -- (2.102,1.959) -- (0.424,0.862) -- cycle;
\end{scope}
\fill (-0.218,-0.433) circle (0.022);
\fill (0.187,-0.530) circle (0.022);
\fill (0.044,-0.167) circle (0.022);
\fill (-0.548,0.009) circle (0.022);
\fill (-0.094,0.405) circle (0.022);
\fill (0.445,-0.261) circle (0.022);
\fill (0.365,0.247) circle (0.022);
\fill (-0.439,0.405) circle (0.022);
\fill (-0.530,-0.322) circle (0.022);
\fill (0.205,0.556) circle (0.022);
\fill (-0.210,0.085) circle (0.022);
\fill (0.618,0.020) circle (0.022);
\fill (0.565,-0.604) circle (0.022);
\fill (-0.228,0.873) circle (0.022);
\fill (0.099,-1.239) circle (0.022);
\fill (-0.864,0.570) circle (0.022);
\fill (-1.068,-0.327) circle (0.022);
\fill (0.725,0.693) circle (0.022);
\fill (1.262,0.288) circle (0.022);
\fill (-0.420,-1.137) circle (0.022);
\fill (0.827,-0.142) circle (0.022);
\fill (-0.500,-0.480) circle (0.022);
\fill (0.391,1.204) circle (0.022);
\fill (-0.925,-0.925) circle (0.022);
\fill (0.033,-0.639) circle (0.022);
\fill (-1.257,0.185) circle (0.022);
\fill (-0.672,1.131) circle (0.022);
\fill (1.166,-0.555) circle (0.022);
\fill (0.698,-1.088) circle (0.022);
\fill (-0.640,0.110) circle (0.022);
\fill (0.221,0.584) circle (0.022);
\fill (-1.612,1.233) circle (0.022);
\fill (0.434,-1.916) circle (0.022);
\fill (0.281,1.754) circle (0.022);
\fill (0.968,-0.936) circle (0.022);
\fill (-1.983,-1.102) circle (0.022);
\fill (-0.530,-1.962) circle (0.022);
\fill (-2.298,-0.086) circle (0.022);
\fill (1.589,-1.616) circle (0.022);
\fill (1.700,0.394) circle (0.022);
\fill (1.655,1.483) circle (0.022);
\fill (-0.858,2.065) circle (0.022);
\fill (2.088,-0.625) circle (0.022);
\fill (-1.231,-0.510) circle (0.022);
\fill (-0.686,1.134) circle (0.022);
\draw[annulus] (0,0) circle (0.620);
\draw[annulus] (0,0) circle (1.320);
\draw[annulus] (0,0) circle (2.350);
\fill[white] (0,0) circle (0.085);
\fill (0,0) circle (0.045) node[below=1.2pt,inner sep=1pt,fill=white,fill opacity=.85,text opacity=1] {\scriptsize$o$};
\node[lab] at (135.0:0.330) {\scriptsize$E_0$};
\node[lab] at (160.0:0.970) {\scriptsize$E_1$};
\node[lab] at (160.0:1.850) {\scriptsize$E_2$};
\node[lab] at (-62:0.620) {\scriptsize$R_1$};
\node[lab] at (-62:1.320) {\scriptsize$R_2$};
\node[lab] at (-62:2.350) {\scriptsize$R_3$};
\coordinate (zoomA) at (0.725,0.693);
\node at (0,-2.75) {\footnotesize(a)};
\end{scope}
\begin{scope}[xshift=4.72cm]
\draw[ball] (0,0) circle (1.714);
\fill[cellfill] (-0.358,-1.316) -- (0.336,-1.230) -- (1.226,-0.052) -- (1.119,0.120) -- (0.968,0.331) -- (0.803,0.531) -- (0.626,0.720) -- (0.437,0.897) -- (0.237,1.062) -- (0.100,1.160) -- (-0.901,0.505) -- (-0.554,-1.099) -- cycle;
\draw[childline] (-0.022,0.402) -- (-0.156,0.413) -- (-0.322,0.299) -- (-0.429,-0.234) -- (-0.140,-0.470) -- (-0.092,-0.477) -- (0.449,-0.208) -- (0.473,-0.100) -- cycle;
\draw[childline] (0.677,0.665) -- (0.622,0.045) -- (1.150,0.069) -- (1.119,0.120) -- (0.968,0.331) -- (0.803,0.531) -- cycle;
\draw[childline] (0.330,-1.231) -- (-0.092,-0.477) -- (-0.140,-0.470) -- (-0.531,-1.125) -- (-0.358,-1.316) -- cycle;
\draw[childline] (-0.429,-0.234) -- (-0.322,0.299) -- (-0.853,0.536) -- (-0.901,0.505) -- (-0.729,-0.291) -- cycle;
\draw[childline] (-0.531,-1.125) -- (-0.140,-0.470) -- (-0.429,-0.234) -- (-0.729,-0.291) -- (-0.554,-1.099) -- cycle;
\draw[childline] (0.790,-0.630) -- (0.449,-0.208) -- (-0.092,-0.477) -- (0.330,-1.231) -- (0.336,-1.230) -- cycle;
\draw[childline] (1.150,0.069) -- (0.622,0.045) -- (0.473,-0.100) -- (0.449,-0.208) -- (0.790,-0.630) -- (1.226,-0.052) -- cycle;
\draw[childline] (-0.853,0.536) -- (-0.322,0.299) -- (-0.156,0.413) -- (-0.239,0.938) -- cycle;
\draw[childline] (-0.239,0.938) -- (-0.156,0.413) -- (-0.022,0.402) -- (0.528,0.812) -- (0.437,0.897) -- (0.237,1.062) -- (0.100,1.160) -- cycle;
\draw[childline] (-0.022,0.402) -- (0.473,-0.100) -- (0.622,0.045) -- (0.677,0.665) -- (0.626,0.720) -- (0.528,0.812) -- cycle;
\draw[cellthick] (-0.358,-1.316) -- (0.336,-1.230) -- (1.226,-0.052) -- (1.119,0.120) -- (0.968,0.331) -- (0.803,0.531) -- (0.626,0.720) -- (0.437,0.897) -- (0.237,1.062) -- (0.100,1.160) -- (-0.901,0.505) -- (-0.554,-1.099) -- cycle;
\draw[hat] (0.853,0.302) -- (0.104,0.037);
\draw[hat] (-0.128,-0.891) -- (-0.016,-0.109);
\draw[hat] (-0.666,0.134) -- (-0.108,0.022);
\draw[hat] (-0.529,-0.646) -- (-0.070,-0.085);
\draw[hat] (0.313,-0.628) -- (0.049,-0.098);
\draw[hat] (0.875,-0.192) -- (0.107,-0.024);
\draw[hat] (-0.444,0.649) -- (-0.062,0.091);
\draw[hat] (0.060,0.724) -- (0.009,0.110);
\draw[hat] (0.329,0.325) -- (0.078,0.077);
\fill (0.919,0.326) circle (0.035);
\fill (-0.138,-0.960) circle (0.035);
\fill (-0.735,0.147) circle (0.035);
\fill (-0.573,-0.701) circle (0.035);
\fill (0.344,-0.691) circle (0.035);
\fill (0.944,-0.207) circle (0.035);
\fill (-0.484,0.707) circle (0.035);
\fill (0.066,0.794) circle (0.035);
\fill (0.379,0.374) circle (0.035);
\fill (0,0) circle (0.065);
\node[plain,anchor=west] at (1.02,-0.50) {\scriptsize$z_w$};
\node[lab] at (-0.17,-0.25) {\scriptsize$z_v$};
\node[plain,anchor=east] at (-0.961,0.055) {\scriptsize$Q_v$};
\node[lab,anchor=south] at (0,1.734) {\scriptsize$\overline B(z_v,b_0\ell(v))$};
\coordinate (zoomB) at (-1.714,0);
\node at (0,-2.75) {\footnotesize(b)};
\end{scope}
\draw[zoom] (zoomA) -- (zoomB);
\begin{scope}[xshift=7.55cm,yshift=1.55cm]
\coordinate (r1) at (1.00,0.00);
\coordinate (r2) at (3.00,0.00);
\coordinate (r3) at (4.70,0.00);
\coordinate (A) at (0.45,-1.05);
\coordinate (B) at (1.05,-1.05);
\coordinate (C) at (1.65,-1.05);
\coordinate (D) at (2.40,-1.05);
\coordinate (E) at (3.00,-1.05);
\coordinate (F) at (3.60,-1.05);
\coordinate (a1) at (0.15,-2.10);
\coordinate (a2) at (0.60,-2.10);
\coordinate (b1) at (0.98,-2.10);
\coordinate (b2) at (1.36,-2.10);
\coordinate (e1) at (2.75,-2.10);
\coordinate (e2) at (3.15,-2.10);
\coordinate (f1) at (3.50,-2.10);
\coordinate (f2) at (3.90,-2.10);
\coordinate (a21) at (0.40,-3.15);
\coordinate (a22) at (0.82,-3.15);
\coordinate (e11) at (2.55,-3.15);
\coordinate (e12) at (2.97,-3.15);
\draw[edge] (r1) -- (A);
\draw[edge] (r1) -- (B);
\draw[edge] (r1) -- (C);
\draw[edge] (r2) -- (D);
\draw[edge] (r2) -- (E);
\draw[edge] (r2) -- (F);
\draw[edge] (A) -- (a1);
\draw[edge] (A) -- (a2);
\draw[edge] (B) -- (b1);
\draw[edge] (B) -- (b2);
\draw[edge] (E) -- (e1);
\draw[edge] (E) -- (e2);
\draw[edge] (F) -- (f1);
\draw[edge] (F) -- (f2);
\draw[edge] (a2) -- (a21);
\draw[edge] (a2) -- (a22);
\draw[edge] (e1) -- (e11);
\draw[edge] (e1) -- (e12);
\draw[stub] (r3) -- ++(-0.09,-0.3);
\draw[stub] (r3) -- ++(0.09,-0.3);
\draw[stub] (C) -- ++(-0.09,-0.3);
\draw[stub] (C) -- ++(0.09,-0.3);
\draw[stub] (D) -- ++(-0.09,-0.3);
\draw[stub] (D) -- ++(0.09,-0.3);
\draw[stub] (a1) -- ++(-0.09,-0.3);
\draw[stub] (a1) -- ++(0.09,-0.3);
\draw[stub] (b1) -- ++(-0.09,-0.3);
\draw[stub] (b1) -- ++(0.09,-0.3);
\draw[stub] (b2) -- ++(-0.09,-0.3);
\draw[stub] (b2) -- ++(0.09,-0.3);
\draw[stub] (e2) -- ++(-0.09,-0.3);
\draw[stub] (e2) -- ++(0.09,-0.3);
\draw[stub] (f1) -- ++(-0.09,-0.3);
\draw[stub] (f1) -- ++(0.09,-0.3);
\draw[stub] (f2) -- ++(-0.09,-0.3);
\draw[stub] (f2) -- ++(0.09,-0.3);
\draw[stub] (a21) -- ++(-0.09,-0.3);
\draw[stub] (a21) -- ++(0.09,-0.3);
\draw[stub] (a22) -- ++(-0.09,-0.3);
\draw[stub] (a22) -- ++(0.09,-0.3);
\draw[stub] (e11) -- ++(-0.09,-0.3);
\draw[stub] (e11) -- ++(0.09,-0.3);
\draw[stub] (e12) -- ++(-0.09,-0.3);
\draw[stub] (e12) -- ++(0.09,-0.3);
\node[active] at (r1) {};
\node[active] at (r2) {};
\node[stopped] at (r3) {};
\node[active] at (A) {};
\node[active] at (B) {};
\node[stopped] at (C) {};
\node[stopped] at (D) {};
\node[active] at (E) {};
\node[active] at (F) {};
\node[stopped] at (a1) {};
\node[active] at (a2) {};
\node[stopped] at (b1) {};
\node[stopped] at (b2) {};
\node[active] at (e1) {};
\node[stopped] at (e2) {};
\node[stopped] at (f1) {};
\node[stopped] at (f2) {};
\node[stopped] at (a21) {};
\node[stopped] at (a22) {};
\node[stopped] at (e11) {};
\node[stopped] at (e12) {};
\node[lab,anchor=east] at (-0.02,0.00) {\scriptsize$\ell$};
\node[lab,anchor=east] at (-0.02,-1.05) {\scriptsize$\ell/8$};
\node[lab,anchor=east] at (-0.02,-2.10) {\scriptsize$\ell/8^{2}$};
\node[lab,anchor=east] at (-0.02,-3.15) {\scriptsize$\ell/8^{3}$};
\draw[densely dashed,line width=.3pt,rounded corners=3pt] (0.2,-0.85) rectangle (3.85,-1.25);
\node[active] at (0.45,-4.3) {}; \node[lab,anchor=west] at (0.55,-4.3) {\scriptsize active};
\node[stopped] at (1.95,-4.3) {}; \node[lab,anchor=west] at (2.05,-4.3) {\scriptsize$\mathcal T_x(W)$};
\node at (4.4,-4.3) {\footnotesize(c)};
\end{scope}
\end{tikzpicture}
\caption{Schematic illustration, not to scale; consecutive scales differ
by the factor $8$. (a) The annuli $E_j$ about the basepoint $o$ with the
root cells of Lemma~\ref{lem:cells}. (b) A cell $Q_v$, the ball
$\overline B(z_v,b_0\ell(v))$ containing it, and its children with the
maps $z_w\mapsto\widehat{z_w}=z_v$. (c) Three trees of the forest of
vertices at a threshold $x^{-1}$: active vertices (filled) and the
vertices of $\mathcal T_x(W)$ (hollow), namely the stopped vertices and
a root below the threshold; the dashed box marks a scale with
$N^*_W(x)=4$ active vertices.}
\label{fig:cells}
\end{figure}
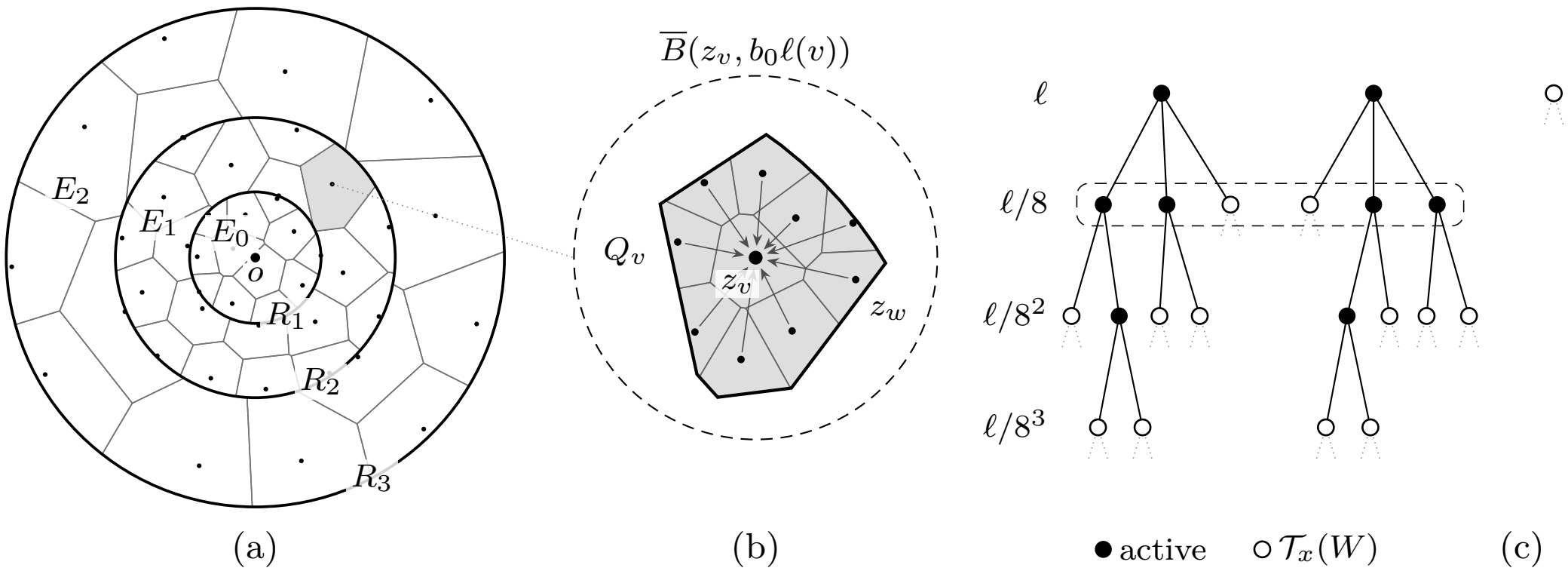

\paragraph{Annuli and scales} Put (see Figure~\ref{fig:cells}(a) and~(b))
\[
R_j:=8^{j}\ (j\ge0),\qquad E_0:=B(o,8),\qquad
E_j:=\{z\in S:R_j\le d(o,z)<8R_j\}\ (j\ge1),
\]
\[
\ell_{j,n}:=R_j8^{-n-1}\ (j,n\ge0),\qquad b_0:=\tfrac87 .
\]

\begin{lemma}[Nested partitions of annuli]\label{lem:cells}
For every $j\ge0$ there are finite sets
$X_{j,0}\subset X_{j,1}\subset\cdots\subset\overline E_j$, maps
$X_{j,n+1}\to X_{j,n}$, $y\mapsto\widehat y$, that fix $X_{j,n}$
pointwise, and Borel sets $Q_{j,n,z}$, $z\in X_{j,n}$, such that for
every $n\ge0$ the set $X_{j,n}$ is a maximal $\ell_{j,n}$-separated subset of
$\overline E_j$, $d(y,\widehat y)<\ell_{j,n}$ for $y\in X_{j,n+1}$, the
sets $Q_{j,n,z}$, $z\in X_{j,n}$, partition $E_j$, and
\begin{equation}
Q_{j,n,z}=\bigcup_{y\in X_{j,n+1},\ \widehat y=z}Q_{j,n+1,y},\qquad
Q_{j,n,z}\subset\overline B(z,b_0\ell_{j,n})\qquad(z\in X_{j,n}).
\label{eq:cell}
\end{equation}
If $E_j=\varnothing$, all these sets are empty.
\end{lemma}

\begin{proof}
Since $S$ is proper, $\overline E_j$ is compact. Choose $X_{j,0}$ as a
maximal $\ell_{j,0}$-separated subset of $\overline E_j$, and for
$n\ge0$ extend $X_{j,n}$ to a maximal $\ell_{j,n+1}$-separated subset
$X_{j,n+1}$ of $\overline E_j$. By
maximality, each $y\in X_{j,n+1}\setminus X_{j,n}$ has a point
$\widehat y\in X_{j,n}$ with $d(y,\widehat y)<\ell_{j,n}$; let
$\widehat y:=y$ otherwise. Let $\Pi_j$ be the set of sequences
$(z_n)_{n\ge0}$ with $z_n\in X_{j,n}$ and $z_n=\widehat{z_{n+1}}$,
with the product topology; it is compact. Each
such sequence converges to a point $\pi((z_n))$ with
$d(z_n,\pi((z_n)))\le\sum_{k\ge n}\ell_{j,k}=b_0\ell_{j,n}$, and
$\pi\colon\Pi_j\to\overline E_j$ is continuous. Its compact image contains
the dense set $\bigcup_nX_{j,n}$, so $\pi$ is onto. Fix total orders on
the finite sets $X_{j,n}$ and order $\Pi_j$ lexicographically: for
distinct $(z_n),(z_n')\in\Pi_j$ put $(z_n)<(z_n')$ if $z_m<z_m'$ for the
first index $m$ with $z_m\ne z_m'$. Each fibre $\pi^{-1}(y)$ is nonempty
and compact and hence has a smallest element $\sigma(y)$. Indeed, define
$\sigma(y)_n$ successively as the smallest value of $z_n$ among the
elements $(z_k)$ of the fibre with $z_k=\sigma(y)_k$ for $k<n$; these
elements form a decreasing sequence of nonempty closed sets, whose
intersection is $\{\sigma(y)\}$ by compactness. Let $n\ge0$. For the
initial segment $\zeta=(z_0,\ldots,z_n)$ of an element of $\Pi_j$ let
$[\zeta]\subset\Pi_j$ be the set of sequences that begin with $\zeta$.
The set of $y\in\overline E_j$ for which $\sigma(y)$ begins with
$\zeta$ equals $\pi([\zeta])$ minus the union of the finitely many sets
$\pi([\zeta'])$, where $\zeta'$ runs through the initial segments of
the same length that are smaller in this order; hence it is Borel. For
$z\in X_{j,n}$ put $Q_{j,n,z}:=\{y\in E_j:\sigma(y)_n=z\}$.
\end{proof}

\subsection{Stopping counts}

\paragraph{Vertices}
The \emph{vertices} are the triples $v=(j,n,z)$ with $j,n\ge0$ and
$z\in X_{j,n}$. For such a vertex we write
\[
Q_v:=Q_{j,n,z},\qquad z_v:=z,\qquad\ell(v):=\ell_{j,n},
\]
call $\ell(v)$ the \emph{scale} of $v$, and call $v$ a \emph{root} if
$n=0$. We say that
$v$ lies in the annulus $E_j$. The \emph{parent} of a nonroot
$v=(j,n+1,z)$ is
\[
\widehat v:=(j,n,\widehat z),
\]
with $z$ regarded as a point of $X_{j,n+1}$. A vertex $w$ is a
\emph{child} of $v$ if $\widehat w=v$, and a \emph{descendant} of $v$
if $v$ is obtained from $w$ by passing to the parent finitely many
times. We write $w\preceq v$ if $w$ is a descendant of $v$ or $w=v$,
and $w\prec v$ if moreover $w\ne v$.
Distinct vertices are distinct triples, even if their sets or points
coincide; empty sets $Q_v$ are allowed. By Lemma~\ref{lem:cells} every
vertex has a child, vertices $v,w$ with $w\not\preceq v$ and
$v\not\preceq w$ have disjoint sets $Q_v,Q_w$, and vertices of equal
scale $\ell(v)=\ell(w)$ are not comparable.

\paragraph{Cells and balls}
Since $b_0<2$, the inclusion in \eqref{eq:cell} gives, for every
vertex $v$,
\begin{equation}
Q_v\subset B\bigl(z_v,2\ell(v)\bigr),\qquad\text{so that}\qquad
\mu\bigl(B(z_v,2\ell(v))\bigr)\ge\mu(Q_v).
\label{eq:cellball}
\end{equation}
This is the form in which Lemma~\ref{lem:packing} applies to the
points of vertices of one scale and one annulus, which are
$\ell$-separated.

\paragraph{Neighbouring annuli}
Vertices of a common scale whose points are close lie in boundedly many
annuli. Indeed, let $c>0$ and let $v$ and $v'$ be vertices of scale $\ell$ in $E_j$
and $E_{j'}$ with $j\le j'$ and $d(z_v,z_{v'})\le c\ell$. If $j'\ge1$,
then $\ell\le R_j$ and $d(o,z_v)\le8R_j$ give
\begin{equation}
R_{j'}\le d(o,z_{v'})\le d(o,z_v)+c\ell\le(8+c)R_j,
\qquad\text{that is,}\quad 8^{j'-j}\le8+c.
\label{eq:annuli}
\end{equation}
Consequently, for fixed $c>0$, the vertices of scale $\ell$ whose
points lie in a given ball of radius $c\ell$ lie in at most $C_c$
annuli.

\paragraph{Active and stopped vertices}
Let $W\ge0$ be a function on the vertices with $W(w)\le W(v)$ for
$w\preceq v$ and $W(v_n)\to0$ along every infinite chain $v_0\succ
v_1\succ\cdots$. As in \cite{KNforests}, for $x>0$ let
\[
\mathcal R_x(W):=\{v:W(v)\ge x^{-1}\},\qquad
\mathcal H_x(W):=\{v\text{ not a root}:W(v)<x^{-1}\le W(\widehat v)\}
\]
be the \emph{active} and \emph{stopped} vertices
(Figure~\ref{fig:cells}(c)), and let
$\mathcal T_x(W)$ consist of $\mathcal H_x(W)$ and the roots $v$ with
$W(v)<x^{-1}$. For a cutoff $\lambda\in(0,\infty]$ put
\begin{equation}
N_W^{\lambda}(x):=\sup_{0<\ell<8\lambda}\#\{v\in\mathcal R_x(W):\ell(v)=\ell\},\qquad
\Phi^{\lambda}_{W}(x):=1+\#\{v\in\mathcal R_x(W):\ell(v)<8\lambda\}.
\label{eq:count-definitions}
\end{equation}
For $\lambda=\infty$ we write $N_W^*$ and $\Phi_{W}$.

\begin{lemma}[Stopping]\label{lem:stopping-counts}
Let $W$ be as above. For every $x>0$ the sets $Q_v$,
$v\in\mathcal T_x(W)$, partition $S$, and the parent of every stopped
vertex is active. Let $\lambda=\lambda(x)\in(0,\infty]$, and suppose
that for large $x$ the set of active vertices of scale less than
$8\lambda$ is finite and nonempty and that its elements have at most
$L(x)$ distinct scales, where $L$ is subpolynomial. Then, for large
$x$,
\begin{equation}
N_W^{\lambda}\le\Phi^{\lambda}_{W}\le1+L\,N_W^{\lambda},
\qquad\text{so that}\qquad
h_\pm\bigl(\Phi^{\lambda}_{W}\bigr)=h_\pm\bigl(N_W^{\lambda}\bigr).
\label{eq:PhiT}
\end{equation}
\end{lemma}

\begin{proof}
Every $y\in S$ lies in a unique $E_j$ and, for each $n$, in a unique
set $Q_{j,n,z}$. Since $W$ tends to zero along this chain of vertices,
there is a first vertex along it with $W<x^{-1}$, and this is the
unique element of $\mathcal T_x(W)$ whose set contains $y$. The parent
of a stopped vertex is active by definition. The inequalities in
\eqref{eq:PhiT} are immediate, and the orders coincide because
$N_W^{\lambda}\ge1$ and $L$ is subpolynomial.
\end{proof}

\paragraph{The envelope}
Following \cite[Section~1.3]{KNneg}, we shall take for $W$ the
envelope
\begin{equation}
\J_r(v):=\sup_{w\preceq v}\mu(Q_w)\ell(w)^{r}
\label{eq:negenvelope}
\end{equation}
on the vertices. For $r>0$ the supremum is attained at $w=v$, because
$Q_w\subset Q_v$ and $\ell(w)\le\ell(v)$ for $w\preceq v$, so that
$\J_r(v)=\mu(Q_v)\ell(v)^{r}$. For $r<0$ the function
$\mu(Q_v)\ell(v)^{r}$ is in general not monotone along chains.

\subsection{Positive orders}

\begin{lemma}[Positive orders]\label{lem:positive}
Let $r>0$, so that $\J_r(v)=\mu(Q_v)\ell(v)^{r}$ for every vertex $v$,
and write $N^*$ and $\Phi$ for $N^*_{\J_r}$ and
$\Phi_{\J_r}$. Then $\Ko(x)<\infty$ for $x>0$, $\Ko(x)\ge1$ for
large $x$, \eqref{eq:PhiT} holds with $\lambda=\infty$, and there is a
subpolynomial function $L$ such that for every $u>0$ and all
sufficiently large $x$
\begin{align}
\qe_{\Phi(x),r}^{r}&\le\Phi(x)L(x)/x,\label{eq:uppererror}\\
\qe_{k,r}^{r}&\ge k/x\qquad(1\le k\le\Ko(x)x^{-u}),\label{eq:lowererror}\\
\Phi(x)&\le L(x)\Ko(x),\qquad\Ko(x)<x^{u}\Phi(x^{1+u}).\label{eq:countcompare}
\end{align}
\end{lemma}

\begin{proof}
\emph{Localization.} Let $x>0$, $\rho>0$ and
$z\in\Gamma_\rho(x)\setminus B(o,2\rho)$, and put $R:=d(o,z)\ge2\rho$.
Since $B(z,\rho)\subset\{d(o,\cdot)>R/2\}$, Markov's inequality and
\eqref{eq:moment} give
\begin{equation}
x^{-1}\le\mu(B(z,\rho))\rho^{r}\le M(R/2)^{-r-\delta}(R/2)^{r}
=M(R/2)^{-\delta},\qquad x^{-1/r}\le\rho\le R/2\le(Mx)^{1/\delta},
\label{eq:ballwindow}
\end{equation}
where $\rho\ge x^{-1/r}$ follows from $\mu\le1$. Thus the centres
counted by $\Ko(x)$ lie in a bounded set and are
$x^{-1/r}$-separated; properness gives $\Ko(x)<\infty$. For fixed
$z\ne o$ and $\rho=d(o,z)/2$ we have $z\notin B(o,2\rho)$ and
$\mu(B(z,\rho))>0$, so $\Ko(x)\ge1$ for large $x$.

For $j\ge1$, \eqref{eq:moment} gives
$\sum_{z\in X_{j,0}}\J_r(j,0,z)=\mu(E_j)(R_j/8)^{r}\le MR_j^{-\delta}$,
and $\J_r(v)\le\ell(v)^{r}$ for every vertex $v$. Since
$\J_r(w)\le8^{-r}\J_r(v)$ for children $w$ of $v$, the function $\J_r$
is nonincreasing and tends to zero along chains, and active vertices
have active roots. Hence there is $A>0$ such that, for large $x$, every
$v\in\mathcal R_x(\J_r)$ satisfies
\begin{equation}
d(o,z_v)\le Cx^{1/\delta},\qquad x^{-1/r}\le\ell(v)\le Cx^{1/\delta},
\qquad\mu(Q_v)\ge\ell(v)^{-r}/x\ge x^{-A}.
\label{eq:cellwindow}
\end{equation}
So $\mathcal R_x(\J_r)$ is finite and meets $O(\log x)$ annuli and
scales. It is nonempty for large $x$, since some root has positive
mass, and Lemma~\ref{lem:stopping-counts} gives \eqref{eq:PhiT}.

\emph{Upper bound for the error.} Let $F$ consist of $o$ and the points
$z_v$ with $v\in\mathcal R_x(\J_r)$; then $\#F\le\Phi(x)$. By
Lemma~\ref{lem:stopping-counts}, $S$ is partitioned by the sets $Q_t$,
$t\in\mathcal T_x(\J_r)$, and $\mu(Q_t)<\ell(t)^{-r}/x$ for these $t$.
We estimate $\int_{Q_t}d(y,F)^{r}\,\d\mu(y)$ for three kinds of~$t$.

First, let $v$ be active, put $\rho:=\ell(v)/8$ and $m:=\rho^{-r}/x$,
and let $t$ run through the stopped children of $v$. Their points $z_t$
are $\rho$-separated and lie in $B(z_v,8\rho)$, and by
\eqref{eq:cellball} we have $Q_t\subset B(z_t,2\rho)$, $\mu(Q_t)<m$ and
$d(y,z_v)\le8b_0\rho$ for $y\in Q_t\subset Q_v$. By
\eqref{eq:cellwindow}, $\rho$ and $m$ satisfy \eqref{eq:window} for
suitable constants, so Lemma~\ref{lem:packing}(c) gives
\[
\sum_t\int_{Q_t}d(y,F)^{r}\,\d\mu(y)\le(8b_0\rho)^{r}\sum_t\mu(Q_t)
\le(8b_0\rho)^{r}\Lambda(x)\,m=(8b_0)^{r}\Lambda(x)/x .
\]
Every stopped vertex is a child of an active vertex. Hence the stopped
vertices contribute at most
$(8b_0)^{r}\Lambda(x)\,\#\mathcal R_x(\J_r)/x$.

Secondly, let $j\ge0$ with $R_j\le x^{1/\delta}$, put $\rho:=R_j/8$ and
$m:=\rho^{-r}/x$, and let $t$ run through the roots in $E_j$ with
$\J_r(t)<x^{-1}$. Their points are $\rho$-separated and lie in
$\overline B(o,8R_j)\subset B(o,72\rho)$, and
$Q_t\subset B(z_t,2\rho)$, $\mu(Q_t)<m$ and $d(y,o)<64\rho$ for
$y\in Q_t$. Again \eqref{eq:window} holds, and
Lemma~\ref{lem:packing}(c) gives
$\sum_t\int_{Q_t}d(y,F)^{r}\,\d\mu(y)\le(64\rho)^{r}\Lambda(x)\,m
=64^{r}\Lambda(x)/x$. There are at most $C\log x$ such $j$.

Thirdly, the remaining elements of $\mathcal T_x(\J_r)$ are roots in
annuli $E_j$ with $R_j>x^{1/\delta}$. Their sets lie in
$\{d(o,\cdot)>x^{1/\delta}\}$, where $d(o,y)^{r}\le
x^{-1}d(o,y)^{r+\delta}$, so they contribute at most $M/x$. Therefore
\[
\qe_{\Phi(x),r}^{r}\le
\frac{(8b_0)^{r}\Lambda(x)\,\#\mathcal R_x(\J_r)
+64^{r}C\Lambda(x)\log x+M}{x}\le\frac{\Phi(x)L(x)}{x}.
\]

\emph{Lower bound for the error.} Since $\Ko(x)$ is a finite
supremum of integers, there are $\rho>0$ and a $\rho$-separated set
$F_0\subset\Gamma_\rho(x)\setminus B(o,2\rho)$ with
$\#F_0=\Ko(x)$. By \eqref{eq:ballwindow}, the radius $\rho$ and the
masses $\mu(B(z,2\rho))\ge\rho^{-r}/x$, $z\in F_0$, satisfy
\eqref{eq:window}, so Lemma~\ref{lem:packing}(c) with $c=4$ and
$\rho'=4\rho$ gives a $4\rho$-separated
$E\subset F_0$ with $\#E\ge\Ko(x)/\Lambda(x)$. Let $k\in\N$ and $F\subset S$ with
$\#F=k$. Each point of $F$ lies within distance less than $2\rho$ of at
most one $z\in E$. For the at least $\#E-k$ remaining centres $z$ we
have $d(y,F)\ge\rho$ on $B(z,\rho)$, and these balls are disjoint.
Hence
\[
\int d(y,F)^{r}\,\d\mu(y)\ge\frac{\#E-k}{x}\ge\frac kx
\qquad\text{if }k\le\Ko(x)x^{-u}\text{ and }2\Lambda(x)\le x^{u}.
\]

\emph{Comparison of counts.} Let $\ell>0$ and let $V$ be a set of $N^*(x)$
active vertices of scale $\ell$; put $\rho:=2b_0\ell$. For $v\in V$,
$Q_v\subset B(z_v,\rho)$, hence $z_v\in\Gamma_\rho(x)$ because
$(2b_0)^{r}\ge1$. If $v$ lies in an annulus $E_j$ with $j\ge1$, then
$2\rho\le4b_0R_j/8<R_j\le d(o,z_v)$, so $z_v\notin B(o,2\rho)$. The
vertices $v\in V$ in $E_0$ with $z_v\in B(o,2\rho)$ have
$\ell$-separated points in $B(o,4b_0\ell)$ with
$\mu(B(z_v,2\ell))\ge\mu(Q_v)$; by \eqref{eq:cellwindow} and
Lemma~\ref{lem:packing}(c) their number is at most $\Lambda(x)$. For
the other $v\in V$, and fixed $v$, the vertices $v'\in V$ with
$d(z_v,z_{v'})<\rho$ have their points in $B(z_v,2b_0\ell)$; within
one annulus these points are $\ell$-separated, so
Lemma~\ref{lem:packing}(c) and the $O(\log x)$ annuli bound their
number subpolynomially. Choosing successively as
in the proof of Lemma~\ref{lem:packing} yields a $\rho$-separated
subset of $\Gamma_\rho(x)\setminus B(o,2\rho)$ with at least
$(N^*(x)-\Lambda(x))/\Lambda'(x)$ points, where $\Lambda'$ is
subpolynomial. Thus $N^*\le\Lambda+\Lambda'\Ko$, and as $\Ko\ge1$,
\eqref{eq:PhiT} gives the first bound in \eqref{eq:countcompare}.
Finally, if $n:=\Phi(y)\le\Ko(x)x^{-u}$ with $y:=x^{1+u}$, then
\eqref{eq:lowererror} at $x$ and \eqref{eq:uppererror} at $y$ give
$n/x\le\qe_{n,r}^{r}\le nL(y)/y<n/x$ for large $x$, which is
impossible.
\end{proof}

\subsection{Negative orders}\label{sec:negative}

\paragraph{Potentials}
Let $r<0$ be admissible, fix $s\in(-r,d_\infty)$
and set $\eta:=s+r>0$. No moment condition is assumed. Note that
$\ell(v)\in8^{\Z}$ for every vertex $v$, and put
\begin{equation}
V_n:=\sup_{F\subset S,\ 1\le\#F\le n}\int d(z,F)^{r}\,\d\mu(z),
\qquad\text{so that}\quad\qe_{n,r}=V_n^{1/r}.
\label{eq:potential-definition}
\end{equation}
\paragraph{The cutoff}
Since $\mu(Q_v)\ell(v)^{r}$ is less than $x^{-1}$ whenever
$\ell(v)>x^{-1/r}$, vertices of such scales can be active for the
envelope \eqref{eq:negenvelope} only through their descendants, and
without a moment condition there may be many of them. We therefore
count with the cutoff $\lambda_x:=x^{-1/r}$ and write
\[
N:=N^{\lambda_x}_{\J_r},\qquad\Phi:=\Phi^{\lambda_x}_{\J_r}.
\]

\begin{lemma}[Localization for negative orders]\label{lem:negative-window}
There is $C_0\ge1$ with
\begin{align}
\mu(B(z,\rho))&\le C_0\rho^{s}\qquad(z\in S,\ \rho>0),\label{eq:Dinfty}\\
V_n&\le\frac{s}{s+r}(C_0n)^{-r/s}\qquad(n\in\N).\label{eq:negpotential}
\end{align}
In particular $\mu$ has no atoms, $0<V_n<\infty$, and $V_n\to\infty$.
There is $A>0$ such that for large $x$, every $\rho>0$ and every
$z\in\Gamma_\rho(x)$ we have
\begin{equation}
(C_0x)^{-1/\eta}\le\rho\le x^{-1/r},\qquad\mu(B(z,\rho))\ge x^{-A};
\label{eq:negwindow}
\end{equation}
moreover $\K(x)<\infty$ for all $x>0$. The supremum in
\eqref{eq:negenvelope} is attained, $\J_r(w)\le\J_r(v)$ for $w\preceq v$,
$\J_r$ tends to zero along every infinite chain, and for large $x$ the
active vertices of scale less than $8\lambda_x$ are finite in number
and have $O(\log x)$ scales, so that
\begin{equation}
N\le\Phi\lessapprox N.
\label{eq:negHT}
\end{equation}
\end{lemma}

\begin{proof}
The definition of $d_\infty$ gives \eqref{eq:Dinfty} for small $\rho$,
and $\mu\le1$ gives it for the remaining $\rho$ after enlarging $C_0$.
For $\#F\le n$, the set $\{z:d(z,F)^{r}>t\}$ is covered by $n$ balls of
radius $t^{1/r}$, so
\[
V_n\le\int_0^\infty\min\{1,C_0nt^{s/r}\}\,\d t=\frac{s}{s+r}(C_0n)^{-r/s}.
\]
Let $K\subset S$ be bounded with $\mu(K)\ge1/2$ and let $\rho>0$. Since
$S$ is proper, there is a finite set $F\subset S$ with $d(z,F)<\rho$
for all $z\in K$, and then $\int d(z,F)^{r}\,\d\mu\ge\rho^{r}/2$;
hence $V_n\to\infty$. For $x>0$, $\rho>0$ and $z\in\Gamma_\rho(x)$,
$x^{-1}\le\mu(B(z,\rho))\rho^{r}\le\min\{\rho^{r},C_0\rho^{\eta}\}$,
which gives the bounds on $\rho$ and then
$\mu(B(z,\rho))\ge\rho^{-r}/x\ge x^{-A}$. Let $F\subset\Gamma_\rho(x)$ be
finite and $\rho$-separated. By \eqref{eq:negwindow} and
Lemma~\ref{lem:packing}(c) with $c=1$, every point of $S$ lies in at
most $\Lambda(x)$ of the balls $B(z,\rho)$, $z\in F$. Integrating the number
of these balls containing a point gives
$\#F\,x^{-A}\le\sum_{z\in F}\mu(B(z,\rho))\le\Lambda(x)$. Thus
$\K(x)\le x^{A}\Lambda(x)<\infty$ for large $x$, and $\K$ is
nondecreasing.

By \eqref{eq:cellball} and \eqref{eq:Dinfty},
$\mu(Q_w)\ell(w)^{r}\le C_1\ell(w)^{\eta}$
for all vertices $w$. Since a vertex has only finitely many descendants
of each scale, the supremum in \eqref{eq:negenvelope} is attained, and
$\J_r(v)\le C_1\ell(v)^{\eta}$. Let $v$ be active with
$\ell(v)<8\lambda_x$, and let $w\preceq v$ attain $\J_r(v)$. Then
\begin{equation}
(C_1x)^{-1/\eta}\le\ell(w)\le\ell(v)<8x^{-1/r},\qquad
\mu(Q_w)\ge\ell(w)^{-r}/x\ge x^{-A}
\label{eq:negcellwindow}
\end{equation}
after enlarging $A$. Hence these vertices have $O(\log x)$ scales.
Active vertices of one scale have disjoint sets $Q_w$, so there are at
most $x^{A}$ of them. Since some set $Q_v$ has positive mass,
$N(x)\ge1$ for large $x$, and Lemma~\ref{lem:stopping-counts} gives
\eqref{eq:negHT}.
\end{proof}

\begin{lemma}[Bounds for the potentials]\label{lem:negative-estimates}
There is a subpolynomial function $L$ such that for large $x$
\begin{align}
V_n&\ge b_0^{r}n/x\qquad(1\le n\le N(x)),\label{eq:negupper}\\
V_n&\le\bigl(\Phi(x)+n\bigr)L(x)/x\qquad(n\in\N).\label{eq:neglower}
\end{align}
\end{lemma}

\begin{proof}
As in \cite[proof of Proposition~2.2]{KNneg}, let $1\le n\le N(x)$,
let $v_1,\ldots,v_n$ be active vertices of one scale less than
$8\lambda_x$, and let $w_i\preceq v_i$ attain
$\J_r(v_i)$. The sets $Q_{w_i}$ are disjoint, and $F:=\{z_{w_1},\ldots,
z_{w_n}\}$ gives $\int d(z,F)^{r}\,\d\mu\ge
b_0^{r}\sum_i\mu(Q_{w_i})\ell(w_i)^{r}=b_0^{r}\sum_i\J_r(v_i)\ge
b_0^{r}n/x$.

For \eqref{eq:neglower} we follow \cite[Lemmas~2.4--2.5 and proof of
Proposition~2.3]{KNneg}. Fix $F\subset S$ with $1\le\#F\le n$ and let
\[
\mathcal A_F:=\{v:\dist(Q_v,F)\ge\ell(v)\}.
\]
If $v\in\mathcal A_F$ and $w\preceq v$, then $w\in\mathcal A_F$. By
Lemma~\ref{lem:stopping-counts}, $S$ is partitioned by the sets $Q_t$,
$t\in\mathcal T_x(\J_r)$, and for all these $t$
\begin{equation}
\mu(Q_t)\ell(t)^{r}\le\J_r(t)<x^{-1};\qquad
\int_{Q_t}d(z,F)^{r}\,\d\mu\le\mu(Q_t)\ell(t)^{r}
\quad\text{if }t\in\mathcal A_F .
\label{eq:stoppedcell}
\end{equation}
We bound the sum of $\mu(Q_t)\ell(t)^{r}$ over three kinds of
$t\in\mathcal T_x(\J_r)$. If $\ell(t)\ge\lambda_x$, then
$\mu(Q_t)\ell(t)^{r}\le\mu(Q_t)/x$; these sets are disjoint and
contribute at most $1/x$. Next, let $v$ be active with
$\ell(v)<8\lambda_x$, put $\rho:=\ell(v)/8$ and $m:=\rho^{-r}/x$, and
let $t$ run through the stopped children of $v$. Their points are
$\rho$-separated and lie in $B(z_v,8\rho)$, and
$Q_t\subset B(z_t,2\rho)$ and $\mu(Q_t)<m$ by \eqref{eq:cellball} and
\eqref{eq:stoppedcell}. By \eqref{eq:negcellwindow}, $\rho$ and $m$
satisfy \eqref{eq:window}, so Lemma~\ref{lem:packing}(c) gives
$\sum_t\mu(Q_t)\ell(t)^{r}\le\rho^{r}\Lambda(x)\,m=\Lambda(x)/x$. As
every stopped vertex of scale less than $\lambda_x$ is a child of such
a $v$, these vertices contribute at most $\Phi(x)\Lambda(x)/x$.
Finally, let $j\ge0$ with $\rho:=R_j/8<\lambda_x$, put $m:=\rho^{-r}/x$,
and let $t$ run through the roots in $E_j$ with $\J_r(t)<x^{-1}$. Their
points are $\rho$-separated and lie in $B(o,72\rho)$, and again
$Q_t\subset B(z_t,2\rho)$ and $\mu(Q_t)<m$, so that
$\sum_t\mu(Q_t)\ell(t)^{r}\le\Lambda(x)/x$; there are at most $C\log x$
such $j$. Together, by \eqref{eq:stoppedcell}, the sets $Q_t$ with
$t\in\mathcal T_x(\J_r)\cap\mathcal A_F$ contribute at most
$(\Phi(x)+C\log x+1)\Lambda(x)/x$ to $\int d(z,F)^{r}\,\d\mu$.

Let $t\in\mathcal T_x(\J_r)\setminus\mathcal A_F$ and
\[
\mathcal S_F(t):=\{v\prec t:\ v\in\mathcal A_F,\ \widehat v\notin\mathcal A_F\}.
\]
The sets $Q_v$, $v\in\mathcal S_F(t)$, are disjoint
and cover $Q_t\setminus F$: if $z\in Q_v\setminus F$ and
$(2b_0+1)\ell(v)\le d(z,F)$, then $v\in\mathcal A_F$. Let
$v\in\mathcal S_F(t)$. Then $\J_r(v)\le\J_r(t)<x^{-1}$. Since
$\widehat v\notin\mathcal A_F$, there are $y\in Q_{\widehat v}$ and
$a(v)\in F$ with $d(y,a(v))<8\ell(v)$, and as
$Q_v\cup\{y\}\subset\overline B(z_{\widehat v},8b_0\ell(v))$ and
$d(z_v,z_{\widehat v})<8\ell(v)$, we obtain
\begin{equation}
d(z_v,a(v))<27\,\ell(v),\qquad Q_v\subset B\bigl(a(v),27\,\ell(v)\bigr).
\label{eq:nearcodepoint}
\end{equation}
For $a\in F$ and $\ell\in8^{\Z}$ let $\Sigma(a,\ell)$ be the sum of
$\mu(Q_v)\ell^{r}$ over the $v\in\bigcup_t\mathcal S_F(t)$ with $a(v)=a$ and
$\ell(v)=\ell$. Disjointness and \eqref{eq:Dinfty} give
\begin{equation}
\Sigma(a,\ell)\le\ell^{r}\mu(B(a,27\ell))\le
\min\{C_2\ell^{\eta},\ell^{r}\}.
\label{eq:first-far-sum}
\end{equation}
Let $\ell_-:=(C_2x)^{-1/\eta}$, $\ell_+:=x^{-1/r}$ and
$\ell\in[\ell_-,\ell_+]$, and put $m:=\ell^{-r}/x$. The vertices in
question have their points in $B(a,27\ell)$, so they lie in at most
$C$ annuli by \eqref{eq:annuli}; within one annulus their points are
$\ell$-separated, and $Q_v\subset B(z_v,2\ell)$ and $\mu(Q_v)<m$
because $\mu(Q_v)\ell^{r}\le\J_r(v)<x^{-1}$. As $\ell$ and $m$ satisfy
\eqref{eq:window}, Lemma~\ref{lem:packing}(c) gives
$\Sigma(a,\ell)\le C\ell^{r}\Lambda(x)\,m=C\Lambda(x)/x$. Summing this
over the at most $C\log x$ scales $\ell\in8^{\Z}\cap[\ell_-,\ell_+]$,
and the two geometric tails in
\eqref{eq:first-far-sum} over $\ell<\ell_-$ and $\ell>\ell_+$, we
obtain, uniformly in $a$, $F$ and $n$,
\[
\sum_{\ell\in8^{\Z}}\Sigma(a,\ell)\le\frac{C}{x}+C\log x\cdot\frac{\Lambda(x)}{x}
\le\frac{L(x)}{x}.
\]
Since $\mu(F)=0$, summing over $a\in F$ and adding the contribution of
$\mathcal T_x(\J_r)\cap\mathcal A_F$ proves \eqref{eq:neglower}.
\end{proof}

\begin{lemma}[Comparison with ball counts]\label{lem:negative-balls}
There is a subpolynomial
function $L$ such that for every $u>0$ and all sufficiently large $x$
\begin{align}
\Phi(x)&\le L(x)\K\bigl((2b_0)^{-r}x\bigr),\qquad\K(x)<x^{u}\Phi(x^{1+u}),
\label{eq:negative-countcompare}\\
\Ko(x)&\le\K(x)\le\Ko(x)+L(x).\label{eq:negrestricted}
\end{align}
Consequently $h_\pm(\K)=h_\pm(\Phi)=h_\pm(N)$.
\end{lemma}

\begin{proof}
Let $v_1,\ldots,v_m$, $m=N(x)$, be active vertices of one scale less
than $8\lambda_x$ and let $w_i\preceq v_i$ attain $\J_r(v_i)$. By
\eqref{eq:negcellwindow}, some scale $\ell$ is shared by at least
$m/(C\log x)$ of the $w_i$. For these, $Q_{w_i}\subset
B(z_{w_i},2b_0\ell)$, hence $z_{w_i}\in\Gamma_{2b_0\ell}((2b_0)^{-r}x)$.
For fixed $i$, the vertices $w_k$ with
$d(z_{w_i},z_{w_k})<2b_0\ell$ lie in at most $C$ annuli by
\eqref{eq:annuli}; within one annulus their points are
$\ell$-separated, and $\mu(B(z_{w_k},2\ell))\ge\mu(Q_{w_k})\ge x^{-A}$
by \eqref{eq:cellball} and \eqref{eq:negcellwindow}, so
Lemma~\ref{lem:packing}(c) bounds their number subpolynomially. Choosing
successively as in the proof of Lemma~\ref{lem:packing} yields a
$2b_0\ell$-separated subset with at least $m/\Lambda'(x)$ points, where
$\Lambda'$ is subpolynomial. Thus $N(x)\le\Lambda'(x)\K((2b_0)^{-r}x)$, and
\eqref{eq:negHT} gives the first bound.

Choose $\rho>0$ and a $\rho$-separated $F_0\subset\Gamma_\rho(x)$ with
$\#F_0=\K(x)$. By \eqref{eq:negwindow} and
Lemma~\ref{lem:packing}(c) with $c=2$
there is a $2\rho$-separated $E\subset F_0$ with
$\#E\ge\K(x)/\Lambda(x)$, where $\Lambda$ is subpolynomial.
The balls $B(z,\rho)$, $z\in E$, are disjoint, and any $n\le\#E$ of
their centres give $V_n\ge n/x$. In particular $V_n\ge n/x$ for
$1\le n\le\K(x)x^{-u}$ and large $x$. If $n:=\Phi(y)\le\K(x)x^{-u}$
with $y:=x^{1+u}$, then \eqref{eq:neglower} at $y$ gives
$n/x\le V_n\le2nL(y)/y<n/x$ for large $x$, which is impossible.

By \eqref{eq:negwindow} and Lemma~\ref{lem:packing}(c) with $c=2$, a
$\rho$-separated subset of $\Gamma_\rho(x)\cap B(o,2\rho)$ has at most
$\Lambda(x)$ points; this proves \eqref{eq:negrestricted}. The final assertion
follows from \eqref{eq:negHT}, \eqref{eq:negative-countcompare} and
\eqref{eq:logtransfer} below.
\end{proof}

\subsection{Proof of Theorem~\ref{thm:restricted}\textup{(i)} and \textup{(ii)}}\label{sec:transfer}

\paragraph{Transfer of orders}
For $f,g\ge1$, replacing $x$ by $cx$ with a fixed $c>0$ does not change
$h_\pm$, and
\begin{equation}
f(x)\le x^{u}g(x^{1+u})\ \text{for large }x,\ \text{for every }u>0
\quad\Longrightarrow\quad h_\pm(f)\le h_\pm(g).
\label{eq:logtransfer}
\end{equation}
Indeed, with $y:=x^{1+u}$ we have
$\log f(x)/\log x\le u+(1+u)\log g(y)/\log y$ for large $x$. Taking
upper limits gives $h_+(f)\le u+(1+u)h_+(g)$. For the lower limits
choose $y_j\to\infty$ with $\log g(y_j)/\log y_j\to h_-(g)$ and put
$x_j:=y_j^{1/(1+u)}$; this gives $h_-(f)\le u+(1+u)h_-(g)$. Let
$u\downarrow0$.

\begin{proof}[Proof of Theorem~\textup{\ref{thm:restricted}(i)} and \textup{(ii)}]
If $S$ is finite, then $\mu$ has an atom, so $d_\infty=0$ and $r>0$;
both dimensions vanish, $\Ko$ is bounded and eventually positive,
and \eqref{eq:dimensions} holds with $h_\pm=0$. Let $S$ be infinite.
Then $\qe_{n,r}>0$ for all $n$ and $\qe_{n,r}\to0$: for $r<0$ this
follows from Lemma~\ref{lem:negative-window}; for $r>0$, given
$n\in\N$, choose $t>0$ and points $z_0,\ldots,z_n\in S$ with mutual
distances greater than $6t$; any $n$ points of $S$ leave one of the
balls $B(z_i,t)$ at distance at least $t$, so
$\qe_{n,r}^{r}\ge t^{r}\min_i\mu(B(z_i,t))>0$, while the codebooks
$\{o,y_1,\ldots,y_n\}$, where $(y_k)_{k\in\N}$ is a dense sequence in
$S$, and dominated convergence with majorant $d(o,\cdot)^{r}$ give
$\qe_{n,r}\to0$.

Let $\Phi$ be as in Lemma~\ref{lem:positive} for $r>0$ and as in
Section~\ref{sec:negative} for $r<0$. By \eqref{eq:PhiT},
\eqref{eq:countcompare}, \eqref{eq:negHT}, \eqref{eq:negative-countcompare}
and \eqref{eq:logtransfer},
\[
\tau_\pm:=h_\pm(\Phi)=
\begin{cases}h_\pm(\Ko),& r>0,\\ h_\pm(\K),& r<0.\end{cases}
\]
Moreover, there are $c>0$ and a subpolynomial function $L$ such that
for every $u>0$ and large~$x$
\begin{equation}
\qe_{n,r}^{r}\le\frac{nL(x)}{x}\quad(n\ge\Phi(x)),\qquad
\qe_{k,r}^{r}\ge\frac{ck}{x}\quad(1\le k\le\Phi(x)x^{-u}).
\label{eq:commonerrors}
\end{equation}
For $r>0$, the first bound follows from \eqref{eq:uppererror} and
monotonicity of $\qe_{n,r}$, and the second from \eqref{eq:lowererror}
with $u/2$, since $\Phi\le L\Ko$ in \eqref{eq:countcompare} and
$L(x)\le x^{u/2}$ for large $x$. For $r<0$, where
$\qe_{n,r}^{r}=V_n$, the first bound follows from
\eqref{eq:neglower}, since $\Phi(x)+n\le2n$ for $n\ge\Phi(x)$, and
the second from \eqref{eq:negupper}, since $\Phi(x)x^{-u}\le N(x)$
for large $x$ by \eqref{eq:negHT}.

\emph{Bounds for $\tau_\pm$.} Let $r>0$. If $\Phi(x_j)\le n_0$ for
some $n_0\in\N$ and some sequence $x_j\to\infty$, then $\qe_{n_0,r}^{r}\le n_0L(x_j)/x_j\to0$, a
contradiction; so $\Phi(x)\to\infty$. If $\Phi(x)x^{-u}\ge1$, then
$k:=\lfloor\Phi(x)x^{-u}\rfloor\ge\Phi(x)x^{-u}/2$ in the second bound
and $\qe_{k,r}\le\qe_{1,r}$ give
$\Phi(x)\le2c^{-1}\qe_{1,r}^{r}x^{1+u}$. Hence $0\le\tau_-\le\tau_+\le1$. Let $r<0$. Then
\eqref{eq:neglower} with $n=1$ gives $\Phi(x)\ge V_1x/L(x)-1$, and
\eqref{eq:negupper} with \eqref{eq:negpotential} gives
$b_0^{r}N(x)/x\le C_sN(x)^{-r/s}$. By \eqref{eq:negHT},
$1\le\tau_-\le\tau_+\le s/(s+r)$.

\emph{Inversion.} Put $\psi(t):=rt/(1-t)$ and
\[
\Delta_n:=\frac{\log n}{-\log\qe_{n,r}},\qquad\text{so that}\qquad
\underline D_r=\liminf_{n\to\infty}\Delta_n,\quad
\overline D_r=\limsup_{n\to\infty}\Delta_n .
\]
Since $\qe_{n,r}\to0$, we have $0<\Delta_n<\infty$ for large $n$. Let
$r>0$. Taking logarithms in \eqref{eq:commonerrors} gives, for every
$u>0$ and all large $x$,
\begin{align}
\Delta_n&\le\frac{r\log n}{\log x-\log n-\log L(x)}
&&(n\ge\Phi(x)),\label{eq:invupper}\\
\Delta_k&\ge\frac{r\log k}{\log x-\log k-\log c}
&&(1\le k\le\Phi(x)x^{-u}),\label{eq:invlower}
\end{align}
provided that the right-hand side is positive and that
$\qe_{n,r}<1$, respectively $\qe_{k,r}<1$. For $r<0$ the same holds
with both inequalities reversed.

Fix $u>0$. By the definition of $\tau_\pm$ as lower and upper limits
there are sequences $(x_j^-)_{j\in\N}$ and $(x_j^+)_{j\in\N}$ of
positive numbers tending to $\infty$ with
\[
\lim_{j\to\infty}\frac{\log\Phi(x_j^-)}{\log x_j^-}=\tau_-,\qquad
\lim_{j\to\infty}\frac{\log\Phi(x_j^+)}{\log x_j^+}=\tau_+ .
\]
We use \eqref{eq:invupper} and \eqref{eq:invlower} in four ways: in
\textup{(a)} and \textup{(c)} for every large $n\in\N$, with $x$
depending on $n$, and in \textup{(b)} and \textup{(d)} for every large
$j\in\N$, with $x$ taken from one of the two sequences. Then we let
$n\to\infty$, respectively $j\to\infty$, and use
$\log L(x)=o(\log x)$.
\begin{enumerate}[label=\textup{(\alph*)}]
\item For $n\in\N$ put $x(n):=n^{1/(\tau_++u)}$. Since
$\Phi(x)\le x^{\tau_++u}$ for large $x$, we have $n\ge\Phi(x(n))$ for
large $n$. Thus \eqref{eq:invupper} holds for $n$ and $x=x(n)$, and
its right-hand side tends to $\psi(\tau_++u)$ as $n\to\infty$.
\item For $j\in\N$ put $n_j:=\Phi(x_j^-)$. Then $n_j\to\infty$ and
$\log n_j/\log x_j^-\to\tau_-$ as $j\to\infty$. Inequality
\eqref{eq:invupper} holds for $n=n_j$ and $x=x_j^-$, and its
right-hand side tends to $\psi(\tau_-)$ as $j\to\infty$.
\item Let $\tau_->2u$, and for $n\in\N$ put
$y(n):=n^{1/(\tau_--2u)}$. Since $\Phi(x)\ge x^{\tau_--u}$ for large
$x$, we have $n\le\Phi(y(n))\,y(n)^{-u}$ for large $n$. Thus
\eqref{eq:invlower} holds for $k=n$ and $x=y(n)$, and its right-hand
side tends to $\psi(\tau_--2u)$ as $n\to\infty$.
\item Let $\tau_+>u$, and for $j\in\N$ put
$k_j:=\lfloor\Phi(x_j^+)(x_j^+)^{-u}\rfloor$. Then, as $j\to\infty$,
we have $k_j\to\infty$ and $\log k_j/\log x_j^+\to\tau_+-u$.
Inequality \eqref{eq:invlower} holds for $k=k_j$ and $x=x_j^+$, and
its right-hand side tends to $\psi(\tau_+-u)$ as $j\to\infty$.
\end{enumerate}
Statements \textup{(a)} and \textup{(c)} bound $\Delta_n$ for all large
$n$, and \textup{(b)} and \textup{(d)} bound it along the sequences
$(n_j)$ and $(k_j)$, which tend to $\infty$. For the lower and upper
limits of $\Delta_n$ this gives the following bounds; for $r<0$ the
inequalities in \eqref{eq:invupper} and \eqref{eq:invlower} are
reversed.
\[
\begin{array}{lll}
 & r>0 & r<0\\[4pt]
\textup{(a)} &
\overline D_{r}\le \psi(\tau_++u) & \underline D_{r}\ge \psi(\tau_++u)\\[3pt]
\textup{(b)} &
\underline D_{r}\le \psi(\tau_-) & \overline D_{r}\ge \psi(\tau_-)\\[3pt]
\textup{(c)} &
\underline D_{r}\ge \psi(\tau_--2u) & \overline D_{r}\le \psi(\tau_--2u)\\[3pt]
\textup{(d)} &
\overline D_{r}\ge \psi(\tau_+-u) & \underline D_{r}\le \psi(\tau_+-u)
\end{array}
\]
An entry is valid if the argument of $\psi$ lies in $(0,1)$ for $r>0$,
respectively in $(1,\infty)$ for $r<0$. Letting $u\downarrow0$ proves
\eqref{eq:dimensions} if $\tau_-,\tau_+\notin\{0,1\}$.

The remaining cases follow from \textup{(a)}--\textup{(d)} as well.
Let $r>0$. If $\tau_-=0$, the right-hand side of \eqref{eq:invupper}
tends to $0$ in \textup{(b)}, so $\underline D_r=0$. If $\tau_+=0$,
then \textup{(a)} gives $\overline D_r\le \psi(u)$, so $\overline D_r=0$. If
$\tau_-=1$, then \textup{(c)} gives $\underline D_r\ge \psi(1-2u)$, and if
$\tau_+=1$, then \textup{(d)} gives $\overline D_r\ge \psi(1-u)$; both bounds
tend to $\infty$ as $u\downarrow0$. Let $r<0$. If $\tau_+=1$, then
\textup{(a)} gives $\underline D_r\ge \psi(1+u)=-r(1+u)/u$, so
$\underline D_r=\overline D_r=\infty$. If $\tau_-=1$, then
\eqref{eq:commonerrors} gives for the sequence $(n_j)$ of \textup{(b)}
$\log V_{n_j}=o(\log n_j)$, hence $\Delta_{n_j}\to\infty$ and
$\overline D_r=\infty$. With $\psi(1):=+\infty$, which is the convention
of Theorem~\ref{thm:main}, this proves
\eqref{eq:dimensions} in all cases.

\emph{Remaining assertions.} For $r<0$, $\tau_-\ge1$ and
\eqref{eq:negrestricted} give $\Ko\ge\K/2$ for large $x$, so
$h_\pm(\Ko)=h_\pm(\K)$. Letting $s\uparrow d_\infty$ gives the upper
bound in \eqref{eq:negativebounds}, and \eqref{eq:negpotential} gives
$\underline D_r\ge s$, hence $\underline D_r\ge d_\infty$. If
$S\subset Y$ is closed, properness of $S$ gives for every $\xi\in Y$ a
nearest point $\xi'\in S$, and $d(z,\xi')\le2d(z,\xi)$ for
$z\in S$; thus intrinsic and ambient errors differ at most by the
factor $2$. Finally, the hypotheses do not depend on $o$, and
\eqref{eq:dimensions} shows that $h_\pm$ is determined by the
dimensions, hence independent of $o$.
\end{proof}

\section{Unrestricted radii and compact spaces}\label{sec:cor}

\begin{proof}[Proof of Theorem~\textup{\ref{thm:restricted}(iii)}]
Let $x>0$ and $\rho>0$, and let $F\subset\Gamma_\rho(x)$ be finite
and
$\rho$-separated. Write $F=F_1\cup F_2\cup F_3$, where
$F_1:=F\cap(D_{\rho}\cup\{o\})$, $F_2$ consists of the points of
$F\setminus F_1$ in $B(o,2\rho)$, and $F_3:=F\setminus(F_1\cup F_2)$.
Then $\#F_3\le\Ko(x)$. If $\rho\ge1$, then $\#F_1\le I(x)$. In every
metric space
\begin{equation}
D_\rho\subset B(o,2\rho),
\label{eq:Dball}
\end{equation}
since $d(o,z)<\rho+d(o,z)/2$ for $z\in D_\rho$. Hence, if $\rho<1$,
then $F_1\subset B(o,2\rho)$, and $x^{-1/r}\le\rho<1$ and
$\mu(B(z,2\rho))\ge\rho^{-r}/x\ge x^{-1}$ for $z\in F_1$, so
Lemma~\ref{lem:packing}(c) bounds $\#F_1$ subpolynomially.

Let $z\in F_2$ and $R:=d(o,z)>0$. Then $B(z,\rho)$ does not
meet $B(o,R/2)$; as $o\in B(o,R/2)$, this forces $\rho\le R$,
and \eqref{eq:moment} gives
\[
x^{-1}\le\rho^{r}\mu(B(z,\rho))\le R^{r}M(R/2)^{-r-\delta},
\qquad x^{-1/r}\le\rho\le R\le Cx^{1/\delta}.
\]
As $F_2\subset B(o,2\rho)$ and $\mu(B(z,2\rho))\ge\rho^{-r}/x$ for
$z\in F_2$, Lemma~\ref{lem:packing}(c) bounds $\#F_2$
subpolynomially. Taking
suprema proves \eqref{eq:allcompare}. Under \eqref{eq:inward}, since
$\Ko\ge1$ for large $x$, we get $\K\lessapprox\Ko$. Hence
$\K(x)<\infty$ for large $x$, and for every $x>0$ since $\K$ is
nondecreasing; the orders of $\K$ and $\Ko$ coincide; and the
assertions of Theorem~\ref{thm:main} follow from part (i).
\end{proof}

\paragraph{Sufficient conditions for \eqref{eq:inward}} Suppose that
\eqref{eq:Psmall} holds. By \eqref{eq:Dball}, the case $\varepsilon=1$
of \eqref{eq:Psmall} gives, for $\rho\ge1$,
\[
P_\rho\bigl(D_{\rho}\bigr)\le P_\rho\bigl(B(o,2\rho)\bigr)
\le C_{1}\bigl(1+\mu(B(o,2))^{-1}\bigr).
\]
Thus $I$ is bounded, and \eqref{eq:inward} holds because
$\Ko\ge1$ for large $x$. Condition \eqref{eq:Psmall} is immediate
from \textup{(P)}. If $S$ is bounded, it follows from
\textup{(P$'$)}: for $\rho\le\diam S$ we have
$\rho\le(\diam S)\,\mu(B(w,2\rho))^{-1}$, and for $\rho>\diam S$ every
$\rho$-separated set has at most one point. Finally, if $d$ is an
ultrametric and $z\in D_{\rho}$, then
$d(o,z)<\max\{\rho,d(o,z)/2\}$ forces $d(o,z)<\rho$; any two points
of $B(o,\rho)$ have distance less than $\rho$, so $I\le2$ and
\eqref{eq:inward} holds.

\paragraph{The constants in the restricted count} We prove
\eqref{eq:constants}. Let $a<a'$ in $(0,1)$; then $\K^{a}\le\K^{a'}$.
Let $x>0$ and $\rho>0$. A centre $z\in\Gamma_\rho(x)$ that is admitted
in $\K^{a'}$ but not in $\K^{a}$ satisfies $\rho\le a'd(o,z)$ and
$z\in B(o,\rho/a)$. By the argument for \eqref{eq:ballwindow}, with $a'$
in place of $1/2$, if $r>0$, and by \eqref{eq:negwindow} if $r<0$, the
radius $\rho$ and $m:=\rho^{-r}/x\le\mu(B(z,2\rho))$ satisfy
\eqref{eq:window} for suitable constants. Hence
Lemma~\ref{lem:packing}(c) bounds the number of such centres in a
$\rho$-separated set by $\Lambda(x)$, and $\K^{a'}\le\K^{a}+\Lambda$.
Now let $r>0$, $\theta<\theta'$ in $(0,1)$ and $\rho\ge1$; then
$I_\theta\le I_{\theta'}$. For
$z\in\Gamma_\rho(x)\cap D_{\rho,\theta'}\setminus D_{\rho,\theta}$ and
$R:=d(o,z)$ the ball $B(z,\rho)$ does not meet $B(o,\theta R)$, so that
$1\le\rho\le R\le Cx^{1/\delta}$ as in the preceding proof, and
$z\in B(o,\rho/(1-\theta'))$ as in \eqref{eq:Dball}. Again
Lemma~\ref{lem:packing}(c) applies and gives
$I_{\theta'}\le I_\theta+\Lambda$. The consequences stated
in Remark~\ref{rem:constants} follow because $\K^{a}\ge1$ for large
$x$.

\begin{proof}[Proof of Theorem~\textup{\ref{thm:main}}]
As just shown, \textup{(P)} implies \eqref{eq:Psmall}, hence
\textup{(P$'$)} and \eqref{eq:inward}. Thus
Theorem~\ref{thm:restricted} applies, with the
point $o$ from \eqref{eq:moment} if $r>0$ and with an arbitrary
$o\in S$ if $r<0$, and its parts (ii) and (iii) give all assertions.
\end{proof}

\begin{proof}[Proof of Corollary~\textup{\ref{cor:compact}}]
Compactness gives \eqref{eq:moment}, and \eqref{eq:inward} holds
because $S$ is bounded. By Theorem~\ref{thm:restricted}(ii) and (iii),
all assertions of Theorem~\ref{thm:main} hold; in particular
$h:=h_+(\K)<\infty$ and the stated formulas hold with $h$ in place of
$q_r$. Choose $s\ge0$ and $C_0\ge1$ with $s+r>0$ and
$\mu(B(z,\rho))\le C_0\rho^{s}$ for all $z,\rho$: take $s=0$, $C_0=1$
if $r>0$, and $-r<s<d_\infty$ if $r<0$
(Lemma~\ref{lem:negative-window}).

Let $q>h$, fix $h<p<q$, and let $C$ and $y_0$ be such that $\K(y)\le Cy^{p}$ for
$y\ge y_0$. For a $\rho$-separated finite $F$ and $t>0$, the points
$z\in F$ with $\mu(B(z,\rho))\ge t$ lie in $\Gamma_\rho(\rho^{-r}/t)$,
and $\rho^{-r}/t\ge C_0^{-1}\rho^{-(s+r)}\ge y_0$ for $t\le
C_0\rho^{s}$ and small $\rho$. Hence
\[
\sum_{z\in F}\mu(B(z,\rho))^{q}
=q\int_0^{C_0\rho^{s}}t^{q-1}\#\{z\in F:\mu(B(z,\rho))\ge t\}\,\d t
\le C_q\rho^{-rq+(s+r)(q-p)},
\]
so $\beta(q)\le rq-(s+r)(q-p)<rq$ and $q_r\le h$.

Conversely, let $q>0$ with $\beta(q)<rq$. Then there are $\varepsilon>0$
and $\rho_0\in(0,1)$ with $Z(q,\rho)\le\rho^{-rq+\varepsilon}$ for
$\rho<\rho_0$. For $x>0$ and $\rho>0$, every $\rho$-separated
$F\subset\Gamma_\rho(x)$
satisfies $\mu(B(z,\rho))^{q}\ge x^{-q}\rho^{-rq}$ for $z\in F$, hence
\[
\#F\le x^{q}\rho^{rq}Z(q,\rho)\le x^{q}\quad(\rho<\rho_0),\qquad
\#F\le P_{\rho_0}(S)\quad(\rho\ge\rho_0).
\]
Thus $h\le q$, and $q_r=h$.
\end{proof}

\section{Examples}\label{sec:examples}

Throughout this section $\mathcal L$ denotes Lebesgue measure on
$[0,1]$.

\begin{example}[A space satisfying \textup{(P)} without doubling]
\label{ex:nondoubling}
There is a compact metric probability space satisfying \eqref{eq:P}
with $d_\infty=1$ and $D_r=1$ for all $r\in(-1,\infty)\setminus\{0\}$
which is not doubling; more precisely,
$\limsup_{\rho\downarrow0}\log\sup_{z}P_\rho(B(z,2\rho))/\log(1/\rho)>0$.

Let $U:=\{u_*\}\cup\bigcup_{j\ge1}U_j$ with disjoint finite sets $U_j$,
$\#U_j=2^{j^2}$, and put $a_j:=2^{-j}$, $\delta_j:=2^{-j^2}$,
\[
d_U(u_*,z):=a_j\ (z\in U_j),\qquad
d_U(z,z'):=\begin{cases}\delta_j,& z\ne z'\in U_j,\\
\max\{a_j,a_k\},& z\in U_j,\ z'\in U_k,\ j\ne k.\end{cases}
\]
This is a compact ultrametric. Let $\nu\{u_*\}=1/2$ and let $\nu$ give
mass $w_j:=c_*2^{-j^4}$ to each point of $U_j$, with $c_*$ chosen such
that $\nu(U)=1$. Let $S:=[0,1]\times U$ with the maximum metric and
$\mu:=\mathcal L\otimes\nu$; then
$\supp\mu=S$.

\emph{Condition \eqref{eq:P}.} We show more: the supremum in
\eqref{eq:P} remains finite with $c\rho$ in place of $2\rho$. Let
$c>1$, $\varepsilon>0$ and
$\rho>0$, and write $B_U$ for balls in $U$. A ball
$B_U(y,c\rho)$ not containing $u_*$ is contained in one set $U_j$, so
its $\rho$-separated subsets have at most
$2^{j^2}\le C_\varepsilon\nu(U_j)^{-\varepsilon}\le
C_\varepsilon\nu(B_U(y,c\rho))^{-\varepsilon}$ points, because
$\nu(U_j)=c_*2^{j^2-j^4}$. Every ball
containing $u_*$ equals $B_U(u_*,c\rho)$, which consists of $B_U(u_*,\rho)$, in which all distances
are less than $\rho$, and of the sets $U_j$ with $\rho\le a_j<c\rho$,
of which there are at most $C_c$. Such a $U_j$ contains at most one point of
a $\rho$-separated set unless $\rho\le\delta_j$, and then
$a_j<c\delta_j$, which bounds $j$ in terms of $c$. Hence
$P_\rho(B_U(u_*,c\rho))\le C_c$. A ball in $S$ is the product of an
interval and a ball in $U$; dividing the interval into at most $C_c$
intervals of length less than $\rho$ and using $\mu(B)\le\nu(B_U)$
proves the claim. On the other hand, $\{1/2\}\times U_j$ consists of
$\delta_j^{-1}$ points with mutual distance $\delta_j$ in a ball of
radius $2\delta_j$.

\emph{Spectrum and dimensions.} Since $\rho\le\sup_z\mu(B(z,\rho))\le
2\rho$ for $\rho\le1/2$, we have $d_\infty=1$. For $q>0$ put
$A_q:=\sum_u\nu\{u\}^{q}=2^{-q}+c_*^{q}\sum_j2^{j^2-qj^4}<\infty$.
For $0<\rho<1/2$ the balls $B_U(y,\rho)$ partition $U$ into sets $U'$. A
$\rho$-separated set contains at most $2/\rho$ points of $[0,1]\times
U'$, and their balls have mass at most $2\rho\nu(U')$. As
$\sum_{U'}\nu(U')^q\le\max\{A_q,1\}$,
\[
Z(q,\rho)\le2^{q+1}\rho^{q-1}\max\{A_q,1\}.
\]
The points $(i\rho,u_*)$, $0\le i\le\lfloor1/\rho\rfloor$, are
$\rho$-separated and their balls have mass at least $\rho/2$. This
gives the reverse bound, so $\beta(q)=1-q$ and $q_r=1/(1+r)$, and it
gives $\K(x)\ge(x/2)^{1/(1+r)}$ by choosing $\rho^{1+r}=2/x$. Hence
$h_-(\K)\ge1/(1+r)=q_r=h_+(\K)$ by Corollary~\ref{cor:compact}, and
Theorem~\ref{thm:main} gives
$D_r=rh/(1-h)=1$ with $h=1/(1+r)$.
\end{example}

\begin{example}[Necessity of the hypotheses]
\label{ex:obstructions}
In parts (a) and (b), $S$ consists of a point $o$ and finite sets $S_j$,
$j\ge1$, with $d(o,z)=\lambda_j$ for $z\in S_j$ and
$d(z,z')=d(o,z)+d(o,z')$ for distinct $z,z'\ne o$. Let $\mu\{o\}=1/2$
and let $\mu$ be uniform on each $S_j$ with $\mu(S_j)=m_j$,
$\sum_jm_j=1/2$; in the formulas for $m_j$ below, $c_*$ is the
constant for which this holds. In all parts $r>0$.

(a) \emph{A compact space without \textup{(P$'$)}.} Let $s>0$,
$\lambda_j=2^{-j}$, $\#S_j=\lceil2^{sj}\rceil$ and $m_j=c_*2^{-j^2}$.
Then $S$ is compact and $D_r=0$, but $\K(x)\asymp x^{s/r}$; thus
the conclusions of Theorem~\ref{thm:main} and
Corollary~\ref{cor:compact} fail without a packing condition.
Indeed, $P_\rho(S)\le C\rho^{-s}$ for $0<\rho\le1$, since a
$\rho$-separated set contains at most one point of
$\{o\}\cup\bigcup_{\lambda_j<\rho/2}S_j$. For $J\in\N$ the codebook
consisting of
$o$ and $S_1\cup\cdots\cup S_J$ has $n_J\asymp2^{sJ}$ points and gives
$\qe_{n_J,r}^{r}\le C_r2^{-(J+1)^2}$, so $D_r=0$. For
$\rho_j=3\lambda_j/2$ the points of $S_j$ are $\rho_j$-separated and
their balls contain $o$, so $\K(2\rho_j^{-r})\ge\#S_j$. Conversely,
$z\in\Gamma_\rho(x)$ forces $\rho\ge x^{-1/r}$, and $\rho>1$ allows at
most $P_1(S)$ points; hence $\K(x)\asymp x^{s/r}$ and
$h_\pm(\K)=s/r>0$, whereas $D_r=0$ corresponds to $h_\pm=0$ in
\eqref{eq:dimensions}. Here \eqref{eq:Pprime} fails, and hence so does
\eqref{eq:P}: for $\rho=2\lambda_j$ the ball $B(o,2\rho)$ has mass at
least $1/2$ and contains the $\#S_j\ge\lambda_j^{-s}$ points of $S_j$,
which are $\rho$-separated. Since
$P_\rho(S)\le C\rho^{-s}$ and $s>0$ is arbitrary, the exponent
$\varepsilon$ in \eqref{eq:Pprime} cannot be replaced by a fixed
positive number.

The same is true of \eqref{eq:P}. Let $T:=[0,1]\times S$ with the
maximum metric and $\mu_T:=\mathcal L\otimes\mu$; then $d_\infty=1$
for $(T,\mu_T)$. Let
$\rho>0$. Dividing $[0,1]$ into
intervals of length less than $\rho$ shows that every ball
$B=B(w,2\rho)$ in $T$ satisfies
$P_\rho(B)\le6P_\rho(S)\le C\min\{\rho,1\}^{-s}$, while
$\mu_T(B)\le\min\{4\rho,1\}$. Hence the supremum in \eqref{eq:P}, formed
for $(T,\mu_T)$, is finite for all $\varepsilon\ge s$. The
quantization errors of $\mu_T$ are at least those of $\mathcal L$, because
$d((t,z),F)\ge\inf_{t'\in F'}|t-t'|$ for the projection $F'$ of $F$ to
$[0,1]$, and
the codebooks $\{i/k:0\le i\le k\}\times(\{o\}\cup S_1\cup\dots\cup S_J)$,
$k\in\N$, with $J:=\lceil(r\log_2k)^{1/2}\rceil$ have $n_k$ points with
$\log n_k/\log k\to1$ and error at most $C/k$. Thus the quantization dimension of $\mu_T$ of order
$r$ equals $1$, which corresponds to $h_\pm=1/(1+r)$ in
\eqref{eq:dimensions}. However, the points $(i\rho_j,z)$ with
$0\le i\le\lfloor1/\rho_j\rfloor$ and $z\in S_j$ are $\rho_j$-separated
and their balls have mass at least $\rho_j/2$. Hence the count
\eqref{eq:Gamma} for $(T,\mu_T)$, again denoted by $\K$, satisfies
\[
\K\bigl(2\rho_j^{-1-r}\bigr)\ge\rho_j^{-1-s}\quad(j\ge1),
\qquad\text{so that}\qquad
h_-(\K)\ge\frac{1+s}{1+r}>\frac1{1+r}.
\]

Restricting the radii does not help in general. For the basepoint $o$
and $\rho\le d(o,z)/2$ the ball $B(z,\rho)$ is $\{z\}$; for $z\in S_j$
the condition $\mu\{z\}\ge x^{-1}$ forces $j\le C\sqrt{\log x}$, so
$\Ko$ is subpolynomial. For a basepoint $o'\in S_1$, however,
$d(o',z)=1/2+\lambda_j$ for $z\in S_j$ and $j\ge2$, so the radii
$\rho_j$ satisfy $\rho_j\le d(o',z)/2$ for large $j$, and the count
\eqref{eq:counts} formed with $o'$ in place of $o$ is at least
$cx^{s/r}$ for large $x$. Thus the conclusion of
Theorem~\ref{thm:restricted}(i) fails without \textup{(P$'$)}, and the
orders of the restricted count depend on the basepoint.

(b) \emph{A proper space satisfying \textup{(P$'$)} but neither
\textup{(P)} nor \eqref{eq:inward}.} Let $\lambda_j=2^{j}$,
$\#S_j=j$ and $m_j=c_*\e^{-4^{j}}$. Bounded sets are finite, so $S$ is
proper, and all moments are finite. A ball $B(z,2\rho)$ is either
$\{z\}$ or contains only $z$, $o$ and points of sets $S_j$ with
$\lambda_j<2\rho$; hence $P_\rho(B(z,2\rho))\le
C(1+\log(2+\rho))^{2}$, and \eqref{eq:Pprime} holds. For $J\in\N$ the codebook
consisting of $o$ and $S_1\cup\cdots\cup S_J$ has $n_J\asymp J^{2}$
points and gives $\qe_{n_J,r}^{r}\le C_r\e^{-c_r4^{J}}$ with some
$c_r>0$, so $D_r=0$. For
$\rho=3\lambda_j/2\ge1$ the points of $S_j$ are
$\rho$-separated, lie in $D_{\rho}$
since $o\in B(z,\rho)$, and satisfy $\mu(B(z,\rho))\rho^{r}\ge
\rho^{r}/2$. Hence $\K(x)=I(x)=\infty$ for all $x>0$, so the
conclusion of Theorem~\ref{thm:main} fails
under \textup{(P$'$)}, while Theorem~\ref{thm:restricted} applies to
$\Ko$. For $a>1$ the count $\K^{a}$ of Remark~\ref{rem:constants}
admits the same balls with radius $\min\{a,3/2\}\lambda_j$, so that
$\K^{a}\equiv\infty$.

(c) \emph{A closed subset of $\R$ with finite moment of order $r$.}
Let $\gamma>1$, $y_j:=2^{2^{j}}$ and $S:=\{y_j:j\in\N\}\subset\R$ with
the Euclidean metric, and let $\mu\{y_j\}:=c_*j^{-\gamma}y_j^{-r}$, where
$c_*$ normalizes the total mass. Then $S$ is a complete doubling metric
space, so
\textup{(P)} holds, and $\int d(y_1,z)^{r}\,\d\mu(z)<\infty$, whereas
\eqref{eq:moment} fails for every $\delta>0$. We claim that
\[
D_r=\frac{r}{\gamma-1},\qquad \K(x)=O(\log\log x),
\]
so that $h_\pm(\K)=h_\pm(\Ko)=0$ and \eqref{eq:dimensions} fails.
Thus $\delta>0$ is needed in Theorems~\ref{thm:main}
and~\ref{thm:restricted}.

The distance from $y_j$ to $S\setminus\{y_j\}$ is at least $y_j/2$,
and $d(y_j,y_n)\le y_j$ for $n<j$. Hence the codebook $\{y_1,\ldots,y_n\}$ gives
$\qe_{n,r}^{r}\le c_*\sum_{j>n}j^{-\gamma}$, and for every $F\subset S$
with $\#F\le n$,
\[
\int d(z,F)^{r}\,\d\mu(z)\ge2^{-r}c_*\sum_{j:\,y_j\notin F}j^{-\gamma}
\ge2^{-r}c_*\sum_{j>n}j^{-\gamma}.
\]
Thus $\qe_{n,r}^{r}\asymp n^{1-\gamma}$ and $D_r=r/(\gamma-1)$. Now let
$F\subset\Gamma_\rho(x)$ be $\rho$-separated. At most three points of
$F$ lie in $(0,2\rho]$. If $y_j\in F$ and $y_j>2\rho$, then
$B(y_j,\rho)=\{y_j\}$, so $c_*j^{-\gamma}(\rho/y_j)^{r}\ge x^{-1}$ and
therefore
\[
\log_2(2\rho)<2^{j}\le\log_2\rho+r^{-1}\log_2(c_*x).
\]
For $\rho\ge1$ the number of such $j$ is at most
$1+\log_2\bigl(1+r^{-1}\log_2(c_*x)\bigr)$, and for $\rho<1$ it is at
most $\log_2\bigl(r^{-1}\log_2(c_*x)\bigr)$. This proves
$\K(x)=O(\log\log x)$.
\end{example}

\end{document}